\documentclass[11pt]{article}
\usepackage[letterpaper,left=1.12in,right=1.12in,top=1.00in,bottom=1.05in]{geometry}
\usepackage[T1]{fontenc}
\usepackage{lmodern}
\usepackage{amsmath,amssymb,amsthm,mathtools}
\usepackage{microtype}
\usepackage{xcolor}
\usepackage{tikz}
\usetikzlibrary{arrows.meta}
\usepackage{cite}
\usepackage{enumitem}
\usepackage{authblk}
\usepackage{needspace}
\makeatletter
\def\hyper@nopatch@bib{}
\makeatother
\usepackage[unicode,colorlinks=true,linkcolor=blue!70!black,citecolor=cyan!60!black,urlcolor=blue!70!black]{hyperref}
\usepackage{bookmark}
\hypersetup{pdftitle={Bootstrap percolation on Hamming graphs},
  pdfauthor={Wanfang Chen and Jiabao Yang}}

\newtheorem{theorem}{Theorem}[section]
\newtheorem{lemma}[theorem]{Lemma}
\newtheorem{corollary}[theorem]{Corollary}

\newtheorem{conjecture}[theorem]{Conjecture}
\newtheorem{question}[theorem]{Question}
\theoremstyle{definition}
\newtheorem{claim}{Claim}
\numberwithin{equation}{section}
\allowdisplaybreaks[1]
\setlist[enumerate]{label=\textup{(\roman*)},leftmargin=2.4em,itemsep=2pt,topsep=4pt,parsep=0pt}
\DeclareMathOperator{\supp}{supp}
\DeclareMathOperator{\spn}{span}
\DeclareMathOperator{\dist}{dist}
\newcommand{\M}{\mathcal M}
\newcommand{\R}{\mathbb R}
\newcommand{\E}{\mathbb E}
\newcommand{\Prob}{\mathbb P}
\newcommand{\arxiv}[1]{\mbox{arXiv:#1}}
\newenvironment{claimproof}{\begin{proof}[Proof of Claim \theclaim]}{\end{proof}}
\newcounter{proofcasegroup}
\newcounter{proofcase}[proofcasegroup]

\newenvironment{proofcases}{\stepcounter{proofcasegroup}}{}
\newcommand{\proofcase}[1]{\par\medskip\noindent\refstepcounter{proofcase}\textbf{Case \theproofcase.} \emph{#1}\enspace\ignorespaces}
\newcommand{\Var}{\operatorname{Var}}
\newcommand{\calG}{\mathcal G}

\begin{document}
\title{Bootstrap percolation on Hamming graphs}
\author[1]{Wanfang Chen\thanks{Email: \texttt{chenwanfang@ustc.edu.cn}}}
\author[2]{Jiabao Yang\thanks{Email: \texttt{jbyang1215@nju.edu.cn}}}
\affil[1]{\small School of Mathematical Sciences, University of Science and Technology of China, Hefei~230026,~P.R.~China}
\affil[2]{\small School of Mathematics, Nanjing University, Nanjing 210093, P.R. China}
\date{}
\maketitle
\vspace{-2.4em}
\begin{abstract}
In $r$-neighbour bootstrap percolation on a finite graph $G$, we initially infect each vertex independently with probability $p$.
At each subsequent step, we infect every healthy vertex with at least $r$ infected neighbours. Once infected, a vertex remains infected.
We say that the initially infected set percolates if all vertices are eventually infected.
For $0<\eta<1$, we denote by $p_\eta(G,r)$ the least $p$ for which the probability of percolation is at least $\eta$.
We call $p_c(G,r)=p_{1/2}(G,r)$ the critical probability.
The Hamming graph $K_q^{\square d}$ is the Cartesian product of $d$ copies of the complete graph $K_q$. In particular, for $q=2$ we obtain the hypercube $[2]^d$.
For each integer $q\ge2$, let $\lambda_q$ be the smallest positive zero of $\sum_{j\ge0}(-1)^jz^j/(j!\,q^{j(j-1)})$.
In this paper, we prove the following results as $d\to\infty$.
\begin{itemize}[leftmargin=1.45em,topsep=4pt,itemsep=4pt,parsep=0pt,partopsep=0pt]
\item For every fixed integer $q\ge2$ and every fixed $0<\eta<1$, we have
\[
p_\eta(K_q^{\square d},2)=
\frac{2q^3\lambda_q}{(q-1)^2d^2}\,q^{-2\sqrt d}
\left(1+\frac{2\ln d+O_{q,\eta}(1)}{\sqrt d}\right).
\]
In particular, we obtain a sharp threshold for every fixed $q\ge3$, answering a question of Kang, Missethan, and Schmid.
By taking $q=2$ and $q=3$, we also answer two questions of Balogh, Bollob\'as, and Morris on the relative error in $p_c([2]^d,2)$ and the critical probability on the torus $\mathbb Z_3^d$, respectively.

\item For every fixed integer $r\ge2$, we prove that $p_c([2]^d,r)=\exp\bigl(-\Theta_r(d^{1/2^{r-1}})\bigr)$. This confirms a conjecture of Balogh, Bollob\'as, and Morris.
\end{itemize}
\end{abstract}



\section{Introduction}
Bootstrap percolation was introduced by Chalupa, Leath, and Reich \cite{CLR} in 1979 in connection with a model of ferromagnetism.
Let $G$ be a graph and let $r$ be a positive integer. In \emph{$r$-neighbour bootstrap percolation} on $G$, we start with a set $A\subseteq V(G)$ of infected vertices.
At each subsequent step, we infect every healthy vertex with at least $r$ infected neighbours. Once infected, a vertex remains infected.
More precisely, we let $A_0=A$ and, for each $j\ge1$, define
\[
A_j:=A_{j-1}\cup\{v\in V(G):|N_G(v)\cap A_{j-1}|\ge r\},
\]
where $N_G(v)$ denotes the neighbourhood of $v$ in $G$.
Thus $A_j$ consists of all vertices infected by time $j$. We define the \emph{closure} of $A$ by $[A]_r:=\bigcup_{j=0}^{\infty}A_j$.
We say that $A$ \emph{percolates} in $G$ if $[A]_r=V(G)$.

A natural question is how likely a random set is to percolate. To study this question, we include each vertex in $A$ independently with probability $p$ and denote the resulting probability measure by $\Prob_p$.
For $0<\eta<1$, we define
\[
p_\eta(G,r)=\inf\{p\in[0,1]:\Prob_p([A]_r=V(G))\ge\eta\}
\quad \text{and} \quad
p_c(G,r)=p_{1/2}(G,r).
\]
We call $p_c(G,r)$ the \emph{critical probability}.
For $0<\varepsilon<1/2$, we call the interval $[p_\varepsilon(G,r),p_{1-\varepsilon}(G,r)]$ the \emph{critical window}.
Along a sequence of graphs, we say that the process has a \emph{sharp threshold} if the width of this window is $o(p_c(G,r))$ for every fixed $0<\varepsilon<1/2$.

In this paper, we study the critical probability as the dimension tends to infinity.
For threshold two, we determine the first two terms of the critical probability on Cartesian powers of a fixed complete graph.
We then consider the hypercube and estimate the critical probability for every fixed threshold.

Throughout this paper, $\ln$ denotes the natural logarithm and $\log$ denotes the logarithm to base two. We use $\mathbf 1_{\mathcal C}$ to denote the indicator of a condition $\mathcal C$.

\subsection{Grids of fixed dimension}

For a positive integer $n$, let $[n]=\{1,\ldots,n\}$. In the grid on $[n]^d$, two vertices are adjacent if they agree in all but one coordinate and differ by one in that coordinate.
When there is no danger of confusion, we also use $[n]^d$ to denote this grid. For fixed $d$ and $r$, the asymptotic behaviour of its critical probability as $n\to\infty$ has been studied extensively.
We first recall a result for the infinite lattice $\mathbb Z^d$ with the same adjacency rule. Here we define $[A]_r$ and $p_\eta$ as above, taking the union over all times in the definition of the closure. Schonmann \cite{Schonmann} proved that $p_c(\mathbb Z^d,r)$ is zero for $r\le d$ and one for $r>d$.
In view of Schonmann's result, it is natural to ask how fast $p_c([n]^d,r)$ tends to zero when $2\le r\le d$.

For $r=2$, Aizenman and Lebowitz \cite{AL} proved that $p_c([n]^d,2)$ has order $(\ln n)^{-(d-1)}$ for every fixed $d\ge2$.
Cerf and Cirillo \cite{CC} determined the order of $p_c([n]^3,3)$, and Cerf and Manzo \cite{CM} extended this result to all fixed $d\ge r\ge3$.
For $(d,r)=(2,2)$ and $(3,3)$, the asymptotic critical probabilities were determined by Holroyd \cite{Holroyd} and by Balogh, Bollob\'as, and Morris \cite{BBM3}, respectively.
The general case was settled by Balogh, Bollob\'as, Duminil-Copin, and Morris \cite{BBDM}, who proved that for all fixed $d\ge r\ge2$, as $n\to\infty$,
\[
p_c([n]^d,r)=\left(\frac{\lambda(d,r)+o(1)}{\ln_{(r-1)}n}\right)^{d-r+1},
\]
where $\ln_{(1)}n=\ln n$, $\ln_{(j+1)}n=\ln(\ln_{(j)}n)$ for $j\ge1$, and $\lambda(d,r)$ is the positive constant defined in \cite{BBDM}.

When $d=r=2$, the constant $\lambda(2,2)$ is equal to $\pi^2/18$.
In this case, Gravner and Holroyd \cite{GH} improved the upper bound on $p_c([n]^2,2)$, and Gravner, Holroyd, and Morris \cite{GHM} improved the lower bound.
The upper bound of Gravner and Holroyd, together with the subsequent lower bound of Hartarsky and Morris \cite{HM}, determines the order of the second term. More precisely, we have
\[
p_c([n]^2,2)=\frac{\pi^2}{18\ln n}-\Theta\bigl((\ln n)^{-3/2}\bigr).
\]
For arbitrary fixed $d\ge r\ge2$, Uzzell \cite{Uzzell} proved that $p_c([n]^d,r)^{1/(d-r+1)}$ is at most $\lambda(d,r)/\ln_{(r-1)}n-c_{d,r}(\ln_{(r-1)}n)^{-3/2}$ for some $c_{d,r}>0$ and all sufficiently large $n$.

\subsection{Two-neighbour bootstrap percolation on Hamming graphs}

We now turn to the case in which $d\to\infty$. We first consider $r=2$.
For the hypercube $[2]^d$, Balogh and Bollob\'as \cite{BB} proved that, for sufficiently large $d$,
\[
\frac{1}{150d^2}\,2^{-2\sqrt d}\le p_c([2]^d,2)\le\frac{5000}{d^2}\,2^{-2\sqrt d}.
\]
By applying a theorem of Friedgut and Kalai \cite{FK}, they further showed that the width of the critical window is $O_\varepsilon(p_c([2]^d,2)/\sqrt d)$ for each fixed $0<\varepsilon<1/2$.

Later, Balogh, Bollob\'as, and Morris \cite{BBM} determined the leading constant. To state their result and our first main theorem, we need the following notation.
For each integer $q\ge2$, let $\lambda_q$ be the smallest positive zero of
\[
f_q(z)=\sum_{j=0}^{\infty}\frac{(-1)^j z^j}{j!\,q^{j(j-1)}}.
\]
We shall show in Lemma \ref{lem:counts} that $1<\lambda_q<1+1/q$.

\begin{theorem}[Balogh, Bollob\'as, and Morris \cite{BBM}]\label{thm:BBM}
For sufficiently large $d$,
\[
\frac{16\lambda_2}{d^2 2^{2\sqrt d}}\left(1+\frac{\log d}{\sqrt d}\right)
\le p_c([2]^d,2)
\le \frac{16\lambda_2}{d^2 2^{2\sqrt d}}\left(1+\frac{5(\log d)^2}{\sqrt d}\right).
\]
\end{theorem}

More generally, Balogh, Bollob\'as, and Morris \cite{BBM} proved that if $n=n(d)\ge2$ and $\ln n=o(d)$, then, as $d\to\infty$,
\[
p_c([n]^d,2)=(4\lambda_2+o(1))\left(\frac{n}{n-1}\right)^2
\frac{1}{d^2}\,2^{-2\sqrt{d\log n}}.
\]
In the case $n=2$, Theorem \ref{thm:BBM} also provides bounds on the relative error. However, these bounds differ by a factor of $5\log d$.
This led Balogh, Bollob\'as, and Morris \cite{BBM} to ask the following question.

\begin{question}\label{prob:cube}
Determine $\alpha\in[1,2]$, if it exists, such that for every fixed $\varepsilon>0$ and sufficiently large $d$,
\begin{equation}\label{eq:question}
\frac{16\lambda_2}{d^2 2^{2\sqrt d}}\left(1+\frac{(\log d)^{\alpha-\varepsilon}}{\sqrt d}\right)
\le p_c([2]^d,2)
\le \frac{16\lambda_2}{d^2 2^{2\sqrt d}}\left(1+\frac{(\log d)^{\alpha+\varepsilon}}{\sqrt d}\right).
\end{equation}
\end{question}

Balogh, Bollob\'as, and Morris \cite{BBM} also proposed the following problem for the torus $\mathbb Z_3^d$.
In this graph, two vertices are adjacent if they differ by $\pm1$ modulo three in one coordinate and agree in all the others.

\begin{question}\label{prob:torus}
Determine the critical probability $p_c(\mathbb Z_3^d,2)$.
\end{question}

To see the connection between these two questions, we observe that both $[2]^d$ and $\mathbb Z_3^d$ are Cartesian powers of complete graphs.
For integers $q\ge2$ and $d\ge1$, let $K_q^{\square d}$ denote the Cartesian product of $d$ copies of the complete graph $K_q$.
The graph $K_q^{\square d}$ is called a Hamming graph. Its vertex set is $[q]^d$, and two vertices are adjacent if and only if they differ in exactly one coordinate.
Since $K_2$ is a path and $K_3$ is a cycle, we have $K_2^{\square d}\cong[2]^d$ and $K_3^{\square d}\cong\mathbb Z_3^d$.
Thus, to answer Questions \ref{prob:cube} and \ref{prob:torus}, it suffices to estimate $p_c(K_q^{\square d},2)$ for fixed $q$ as $d\to\infty$.

When $d$ is fixed and $q\to\infty$, bootstrap percolation on $K_q^{\square d}$ was studied by Gravner, Hoffman, Pfeiffer, and Sivakoff \cite{GHPS} and by Slivken \cite{Slivken}.
Kang, Missethan, and Schmid \cite{KMS} considered the case in which the dimension tends to infinity. They proved that, as $d\to\infty$ and for $2\le q\le 2^{\sqrt d}$,
\[
p_c(K_q^{\square d},2)=\Theta\bigl(d^{-2}q^{1-2\sqrt d}\bigr).
\]
In view of this estimate, they asked the following question.

\begin{question}[Kang, Missethan, and Schmid {\cite{KMS}}]\label{prob:KMS}
Determine a sharp threshold for $2$-neighbour bootstrap percolation on $K_q^{\square d}$ for $q\ge3$.
\end{question}

Our first main result answers the preceding questions for fixed $q\ge2$. In fact, we determine the first two terms of $p_\eta(K_q^{\square d},2)$ for every fixed $0<\eta<1$.

\begin{theorem}\label{thm:hamming}
For every fixed integer $q\ge2$ and every fixed $0<\eta<1$, as $d \to \infty$ we have
\[
p_\eta(K_q^{\square d},2)=
\frac{2q^3\lambda_q}{(q-1)^2d^2}\,q^{-2\sqrt d}
\left(1+\frac{2\ln d+O_{q,\eta}(1)}{\sqrt d}\right).
\]
\end{theorem}

To see that the threshold is sharp, we fix $0<\varepsilon<1/2$ and apply Theorem \ref{thm:hamming} with $\eta=\varepsilon$, $1/2$, and $1-\varepsilon$. We obtain
\[
p_{1-\varepsilon}(K_q^{\square d},2)-p_\varepsilon(K_q^{\square d},2)
=O_{q,\varepsilon}\left(\frac{p_c(K_q^{\square d},2)}{\sqrt d}\right).
\]
It follows that the width of the critical window is $o(p_c(K_q^{\square d},2))$. This answers Question \ref{prob:KMS} for every fixed $q\ge3$.

Taking $\eta=1/2$ in the cases $q=2$ and $q=3$ of Theorem \ref{thm:hamming}, we obtain the following two corollaries. The first determines both the exponent in Question \ref{prob:cube} and the leading coefficient of the relative error, while the second answers Question \ref{prob:torus}.

\begin{corollary}\label{cor:cube}
As $d\to\infty$, we have
\[
p_c([2]^d,2)=\frac{16\lambda_2}{d^2}\,2^{-2\sqrt d}
\left(1+\frac{2\ln d+O(1)}{\sqrt d}\right).
\]
In particular, $\alpha=1$ is the unique exponent satisfying \eqref{eq:question}.
\end{corollary}

To verify the last assertion, we note that $2\ln d+O(1)=(2\ln 2+o(1))\log d$. It follows that both inequalities in \eqref{eq:question} hold for $\alpha=1$.
On the other hand, if $\alpha>1$, then the lower bound in \eqref{eq:question} fails for every $0<\varepsilon<\alpha-1$ and sufficiently large $d$.

\begin{corollary}\label{cor:torus}
As $d\to\infty$, we have
\[
p_c(\mathbb Z_3^d,2)=\frac{27\lambda_3}{2d^2}\,3^{-2\sqrt d}
\left(1+\frac{2\ln d+O(1)}{\sqrt d}\right).
\]
\end{corollary}

\subsection{General thresholds on the hypercube}

We next consider $[2]^d$ for an arbitrary fixed threshold $r$.
For each integer $i\ge0$, let $V_i=\{0,1\}^i$, where $V_0$ consists of the empty tuple. We identify the vertex set of $[2]^i$ with $V_i$ by relabelling $1$ and $2$ as $0$ and $1$, respectively, in each coordinate.
The distance between two vertices of $[2]^d$ is the number of coordinates in which they differ. 
For $r=1$, every nonempty initial set percolates in $[2]^d$ since the hypercube is connected. Thus $p_c([2]^d,1)=1-2^{-1/2^d}$.

For threshold two, it follows from Corollary \ref{cor:cube} that $-\ln p_c([2]^d,2)\sim 2(\ln 2)\sqrt d$.
Balogh, Bollob\'as, and Morris proposed the following conjecture on the order of the negative logarithm of the critical probability for general fixed $r\ge2$.

\begin{conjecture}[Balogh, Bollob\'as, and Morris {\cite{BBM}}]\label{conj:bbm}
For every fixed integer $r\ge2$, as $d\to\infty$,
\[
p_c([2]^d,r)=\exp\bigl(-\Theta_r(d^{1/2^{r-1}})\bigr).
\]
\end{conjecture}

For example, the conjecture predicts that $-\ln p_c([2]^d,3)$ has order $d^{1/4}$.
Our second main result confirms Conjecture \ref{conj:bbm}. In fact, we estimate the probability of percolation on both sides of the threshold.

\begin{theorem}\label{thm:cube}
For every fixed integer $r\ge2$, there exist constants $C_r>c_r>0$ such that the following bounds hold for all sufficiently large $d$, where $t=d^{1/2^{r-1}}$.
\[
 \Prob_{e^{-C_rt}}([A]_r=V_d)\le e^{-d}
 \quad \text{and} \quad
 \Prob_{e^{-c_rt}}([A]_r\ne V_d)\le \exp(-2^{d/2}).
\]
In particular, $e^{-C_rt}\le p_c([2]^d,r)\le e^{-c_rt}$.
\end{theorem}

Combining Theorem \ref{thm:cube} with the sharp threshold theorem of Friedgut and Kalai \cite{FK}, we obtain the following bound on the width of the critical window.

\begin{corollary}\label{cor:width}
For every fixed integer $r\ge2$, there is a constant $K_r>0$ such that, for sufficiently large $d$ and every $0<\varepsilon<1/2$, the width of the critical window on $[2]^d$ is at most
\[
K_r\,\frac{\ln(2/\varepsilon)}{d^{\,1-1/2^{r-1}}}\,p_c([2]^d,r).
\]
\end{corollary}

It follows that for fixed $r$ and $\varepsilon$, the width of the critical window is $o(p_c([2]^d,r))$. Thus the process has a sharp threshold.
For $r=2$, we recover the bound of Balogh and Bollob\'as \cite{BB} up to a constant factor. For $r=3$, we see that the width of the critical window divided by $p_c([2]^d,3)$ is $O_\varepsilon(d^{-3/4})$.

By keeping track of the dependence on $r$ in the proof of Theorem \ref{thm:cube}, we can also allow $r$ to grow with $d$.

\begin{corollary}\label{cor:slow-growth}
Suppose that $r=r(d)$ is an integer with $r\to\infty$ and $r=o(\ln\ln d)$. Then
\[
 \ln\ln\frac{1}{p_c([2]^d,r)}\sim\frac{\ln d}{2^{r-1}}
 \quad\text{as }d\to\infty.
\]
\end{corollary}

\subsection{Outline of the proofs}

\noindent\textbf{Hamming graphs.}\quad
The proof of Theorem \ref{thm:hamming} occupies Sections \ref{sec:hamming}--\ref{sec:h-upper}.
We first explain the origin of the term $2\ln d/\sqrt d$.
By fixing $d-k$ coordinates in $K_q^{\square d}$, we obtain a copy of $K_q^{\square k}$, which we call a projection of dimension $k$.
We call the remaining $k$ coordinates free.
A set spans a projection if its closure is the vertex set of that projection.
Suppose that all vertices of a projection are infected and that some other infected vertex differs from the prescribed values in exactly two fixed coordinates. By Lemma \ref{lem:merge}, we may then free both coordinates.
Starting with a single vertex and repeating this step $\ell$ times, we obtain a set of $\ell+1$ vertices that spans a projection of dimension $2\ell$.
The same set may arise from several such orders. To count each set only once, we consider in Subsection \ref{subsec:enumeration} the pairs of coordinates that can be freed at the last step.

Let $p_*=\frac{2q^3\lambda_q}{(q-1)^2d^2}\,q^{-2\sqrt d}$. We consider $p=p_*y$ with $1\le y\le2$.
For $\ell=\lceil\sqrt d\rceil$, we show that the expected number of sets of this form contained in $A$ is of order $d^{-2}y^{\sqrt d}$.
Hence this expectation is bounded above and below by positive constants if and only if
\[
\sqrt d\,\ln y=2\ln d+O(1),
\quad\text{or equivalently,}\quad
y=1+\frac{2\ln d+O(1)}{\sqrt d}.
\]

To prove the lower bound on $p_\eta$, we must also account for projections spanned in other ways.
By Lemma \ref{lem:merge}, if $A$ percolates, then we can obtain the whole graph from the singleton projections $\{v\}$ with $v\in A$ by successively replacing two projections at distance at most two by the closure of their union.
We consider the first such merge that produces a projection of dimension at least $\lceil2\sqrt d\rceil$. By our choice of the merge, both projections involved have dimension less than $\lceil2\sqrt d\rceil$.
In Section \ref{sec:h-lower}, we count the possible pairs of projections and their spanning sets. We thereby obtain an upper bound of $O_q(d^{-2}y^{\sqrt d})$ on the probability of percolation.

To prove the upper bound on $p_\eta$, we use the second moment method.
Here we choose $\ell-\lceil\sqrt d\rceil$ to be a fixed nonnegative integer, as specified in Subsection \ref{subsec:growth}. In Subsection \ref{subsec:pairs}, for each projection of dimension $2\ell$, we retain at least half of the sets that span it by freeing two coordinates at each step. We then count pairs of these sets according to the size of their intersection.
In Subsection \ref{subsec:h-upper}, we use this count to bound the variance of the number of retained sets contained in $A$. Finally, in Subsection \ref{subsec:growth}, we show that the infection is likely to spread from a suitable projection to the whole graph.

\medskip
\noindent\textbf{The hypercube.}\quad
We prove Theorem \ref{thm:cube} in Sections \ref{sec:upper} and \ref{sec:closed}.
For $q=2$, the projections considered above are precisely the faces of $[2]^d$. To prove the upper bound in Theorem \ref{thm:cube} for $r\ge2$, we free one coordinate at a time.
To see why this leads to an induction on the threshold, suppose that all vertices of a face of dimension $i$ are infected.
By freeing one fixed coordinate, we obtain a larger face consisting of the original face and its opposite face. Each vertex of the opposite face already has an infected neighbour in the original face. It therefore suffices to show that the initially infected vertices in the opposite face percolate there at threshold $r-1$.
Starting from one infected vertex and freeing coordinates in a fixed order, we encounter disjoint opposite faces of dimensions $0,1,\ldots,d-1$.
Hence the corresponding events are independent, which explains the product in \eqref{eq:one}.

For $0<p\le1$, let $u=1+\ln(1/p)$ and $\tau=2^{r-2}$.
By induction, we show that each of the first $O_r(u^\tau)$ factors is at least $\exp(-O_r(u^\tau))$.
Hence their product is at least $\exp(-O_r(u^{2\tau}))$.
In Section \ref{sec:upper}, we show that the product of the remaining factors is bounded away from zero. By considering many disjoint starting faces, we then deduce that a dimension of order $u^{2\tau}$ suffices at threshold $r$.
At threshold one, a dimension of order $u$ suffices. Thus, whenever we increase the threshold by one, the exponent of $u$ doubles. Solving $u^{2^{r-1}}=d$ for $u$, we obtain $d^{1/2^{r-1}}$.

To prove the lower bound on $p_c([2]^d,r)$, we start with the partition of $A$ into singletons and repeatedly merge two parts.
When we merge a small part with a much larger one, the main difficulty is to bound the number of possible positions of the smaller part.
To this end, in Section \ref{sec:closed} we associate with each small part a sequence of nested sets, the largest of which contains the part. Each set in the sequence is closed at a specified threshold. Here a set is closed at threshold $\ell$ if each vertex outside it has fewer than $\ell$ neighbours in it.
We then use the difference of two nested sets associated with the larger part to count the possible positions of the smaller one. The sizes of the two parts determine which two sets we use.
We describe the merging procedure in Subsection \ref{sec:lower}. In Subsection \ref{subsec:part-count}, we count the possible parts and show that, for small $p$, the associated closed sets are unlikely to cover the cube.
Finally, in Subsection \ref{subsec:consequences}, we deduce Corollary \ref{cor:width} from Theorem \ref{thm:cube} and the sharp threshold theorem of Friedgut and Kalai \cite{FK}. We then prove Corollary \ref{cor:slow-growth} by tracing the constants in the two bounds.

\section{Sequentially spanning sets in Hamming graphs}\label{sec:hamming}
We begin the proof of Theorem \ref{thm:hamming} by counting sets that span a projection by freeing two coordinates at each step.
We shall use this count twice, first for the lower bound in Section \ref{sec:h-lower} and then for the upper bound in Section \ref{sec:h-upper}.

Throughout Sections \ref{sec:hamming}--\ref{sec:h-upper}, we fix $q\ge2$ and consider two-neighbour bootstrap percolation on $K_q^{\square d}$.
We take $K_q^{\square 0}$ to consist of a single vertex.
We use $c$ and $C$ to denote positive constants which may depend on $q$ and may vary from line to line. For nonnegative $u$ and $v$, the notation $u\asymp v$ means that $cv\le u\le Cv$. A subscript indicates that the constants may depend on an additional parameter besides $q$.
For integers $0\le j\le n$, let $(n)_j=n!/(n-j)!$.

\subsection{Projections and spanning orders}\label{subsec:counts}

We fix $I\subseteq[d]$ and choose a value $a_j\in[q]$ for each $j\in[d]\setminus I$.
Following Kang, Missethan, and Schmid \cite{KMS}, we call the subgraph $F$ of $K_q^{\square d}$ induced by
\[
\{(x_1,\ldots,x_d)\in[q]^d:x_j=a_j\text{ for every }j\in[d]\setminus I\}
\]
a \emph{projection}.
We call the coordinates in $I$ \emph{free} and the remaining coordinates \emph{fixed}.
We define the \emph{dimension} of $F$, denoted by $\dim F$, to be the number of free coordinates of $F$.
Thus $\dim F=|I|$ and $F\cong K_q^{\square |I|}$.
When there is no danger of confusion, we also use $F$ to denote its vertex set.

For a nonempty set $B\subseteq[q]^d$, let
\[
D(B)=\{i\in[d]:x_i\ne y_i\text{ for some }x,y\in B\}.
\]
All vertices of $B$ agree in each coordinate outside $D(B)$. We fix these coordinates at their common values, leave the coordinates in $D(B)$ free and denote the resulting projection by $H(B)$.
Every projection containing $B$ must have all coordinates in $D(B)$ free. It follows that $H(B)$ is the smallest projection containing $B$.
In particular, $\dim H(B)=|D(B)|$.

We say that $B$ \emph{spans} a projection $F$ if $[B]_2=F$.
We say that a projection $F$ is \emph{internally spanned} by $A$ if $A\cap F$ spans $F$, that is, if $[A\cap F]_2=F$.

For two vertices $x,y\in[q]^d$, their distance $\dist(x,y)$ is the number of coordinates in which they differ.
For two nonempty sets $U,V\subseteq[q]^d$, we define
\[
\dist(U,V)=\min\{\dist(x,y):x\in U,\ y\in V\}.
\]
For convenience, we abbreviate $\dist(\{x\},V)$ to $\dist(x,V)$.

We shall use the following properties of projections, which follow from Lemmas 2.6, 2.7 and 2.11 in the preprint version of \cite{KMS}.

\begin{lemma}[Kang, Missethan, and Schmid {\cite{KMS}}]\label{lem:merge}
Let $F$ be a projection of $K_q^{\square d}$.
\begin{itemize}
\item $F$ is closed, that is, $[F]_2=F$.
\item If $U$ and $V$ are projections at distance at most two, then $[U\cup V]_2$ is a projection.
\item If $B$ spans $F$ and $h=|B|-1$, then there exist families $\mathcal S_0,\ldots,\mathcal S_h$ of projections with $\mathcal S_0=\{\{v\}:v\in B\}$ and $\mathcal S_h=\{F\}$ such that, for each $0\le i<h$, there are distinct members $U,V\in\mathcal S_i$ with $\dist(U,V)\le2$ and
\[
\mathcal S_{i+1}=(\mathcal S_i\setminus\{U,V\})\cup\{[U\cup V]_2\}.
\]
\end{itemize}
\end{lemma}

It follows from the first part of Lemma \ref{lem:merge} that an infection starting in a projection cannot spread outside it. Thus, when considering internal spanning at threshold two, we may restrict the process to the projection.

We call the operation in the last part of Lemma \ref{lem:merge} a \emph{merge}.
We first explain why we may perform exactly $|B|-1$ merges. If one of the current projections contains another, we merge these two first. Otherwise, the closure of the union of two current projections cannot coincide with a third projection, as the latter would contain both. In either case, the number of projections decreases by one.
We observe that each merge preserves the closure of the union of the current projections. When no further merge is possible, the remaining projections are pairwise at distance at least three. Their union is closed, since a vertex outside the union can have neither two neighbours in one projection nor a neighbour in each of two projections. It follows that their union is $F$. As $F$ is connected, only one projection remains.
At each stage, the current projections are spanned by the classes of a partition of $B$. Indeed, we start with singleton classes and, whenever we merge two projections, we take the union of the corresponding classes.

This observation applies to every sequence in Lemma \ref{lem:merge}. Indeed, if $|B|-1$ merges reduce $|B|$ projections to one, then each merge must reduce their number by exactly one.
We next determine the projection obtained by merging $U$ and $V$, where $\dist(U,V)\le2$.
By Lemma \ref{lem:merge}, $[U\cup V]_2$ is a projection containing $U\cup V$. Hence it also contains the smallest such projection, namely $H(U\cup V)$.
On the other hand, since every projection is closed, we have
\[
[U\cup V]_2\subseteq[H(U\cup V)]_2=H(U\cup V).
\]
It follows that $[U\cup V]_2=H(U\cup V)$.

We now determine the dimension of $H(U\cup V)$. Let $\dim U=i$, $\dim V=j$, $|D(U)\cap D(V)|=t$ and $\dist(U,V)=\rho$.
If a coordinate is fixed at different values in $U$ and $V$, then every vertex of $U$ differs from every vertex of $V$ in that coordinate.
In every other coordinate, we may choose the same value for a vertex of $U$ and a vertex of $V$. As we can make these choices independently, there are exactly $\rho$ coordinates fixed at different values in $U$ and $V$.
Hence the free coordinates of $H(U\cup V)$ consist of these $\rho$ coordinates together with the $i+j-t$ coordinates in $D(U)\cup D(V)$.
We thus have
\begin{equation}\label{eq:dimension}
\dim H(U\cup V)=i+j-t+\rho.
\end{equation}

We shall be particularly interested in the case in which we add a single vertex at distance two. We say that a sequence $v_0,\ldots,v_m$ is \emph{sequentially spanning} if $\dist(v_i,H(\{v_0,\ldots,v_{i-1}\}))=2$ for $1\le i\le m$.
By Lemma \ref{lem:merge} and \eqref{eq:dimension}, each vertex after the first frees exactly two coordinates. Hence, by induction, $\{v_0,\ldots,v_m\}$ spans a projection of dimension $2m$.
We say that a set $S$ \emph{sequentially spans} a projection $F$ if $H(S)=F$ and the vertices of $S$ can be ordered to form a sequentially spanning sequence.
We call such an order a \emph{spanning order} of $S$.

To count sequentially spanning sequences and sets, we shall use the constants
\[
\beta=\frac{(q-1)^2}{2}
\quad \text{and} \quad
\gamma=\frac{q\beta}{\lambda_q}.
\]
We first recall the following result on sequences, which is Lemma 4.2 in the preprint version of \cite{KMS}.

\begin{lemma}[Kang, Missethan, and Schmid {\cite{KMS}}]\label{lem:orders}
For $0\le 2m\le n$, the number of sequentially spanning sequences $v_0,\ldots,v_m$ in $K_q^{\square n}$ is $(n)_{2m}\beta^m q^{n+m(m-1)}$.
\end{lemma}

\subsection{Counting sequentially spanning sets}\label{subsec:enumeration}
We now turn to the enumeration of sets. We fix a projection $F$ of dimension $2m$ and denote by $N_m$ the number of sets that sequentially span $F$. Each such set has $m+1$ vertices, but it may admit several spanning orders, possibly with different first vertices.
Since we shall also need to specify the first vertex, we let $\widehat N_m$ denote the number of pairs $(S,v)$ such that $S$ sequentially spans $F$ and some spanning order of $S$ begins with $v$.
Here we count each pair $(S,v)$ only once, regardless of how many spanning orders begin with $v$.
As both numbers depend only on $q$ and $m$, we may take $F=K_q^{\square 2m}$ for each $m\ge0$.

By Lemma \ref{lem:orders} with $n=2m$, the total number of spanning orders is $(2m)!\beta^m q^{m(m+1)}$.
Comparing this number with the estimate in the following lemma, we see that the average number of spanning orders of a set that sequentially spans $F$ is
\[
\frac{(2m)!\beta^m q^{m(m+1)}}{N_m}\asymp\left(\frac{q\beta}{\gamma}\right)^m=\lambda_q^m.
\]

\begin{lemma}\label{lem:counts}
We have $1<\lambda_q<1+1/q$, and for all $m\ge0$,
\[
N_m\asymp \widehat N_m\asymp (2m)!\,\gamma^m q^{m^2}.
\]
\end{lemma}

\begin{proof}
Following the argument of Balogh, Bollob\'as, and Morris \cite{BBM} in Section 3 of their paper, we apply the inclusion--exclusion principle to the pairs of coordinates that can be freed last.
We treat the two counts simultaneously. Let $Z_m$ denote either $N_m$ or $\widehat N_m$. When counting a pair $(S,v)$ in $\widehat N_m$, we consider only spanning orders of $S$ beginning with $v$.

We first note that $N_0=\widehat N_0=1$.
For $m=1$, we have $q^2$ choices for the first vertex and $(q-1)^2$ choices for the second.
Since either vertex can occur first, we have $N_1=q^2\beta$ and $\widehat N_1=2q^2\beta$.

In what follows, we suppose that $m\ge2$.
For a set $S$ that sequentially spans $F$, we call a pair of coordinates an \emph{ending} of $S$ if some spanning order of $S$ frees this pair at the last step.
Similarly, we call it an ending of $(S,v)$ if the pair can be freed last in a spanning order of $S$ beginning with $v$.
In each coordinate of an ending, the last vertex differs from the common value of all the other vertices.
Since $|S|=m+1\ge3$, either coordinate of an ending uniquely determines the last vertex. We claim that a vertex can be the unique exception in at most two coordinates.
Indeed, suppose that a vertex is the unique exception in at least three coordinates. If it occurs first in a spanning order, then the second vertex differs from it in at least three coordinates. Otherwise, it frees at least three coordinates when it is added. In either case, we obtain a contradiction.
It follows that distinct endings are disjoint and correspond to distinct vertices. To apply inclusion--exclusion, we need the following observation.

\begin{claim}\label{cl:delete}
Let $j$ endings of $S$ or of $(S,v)$ be given, as appropriate.
After deleting the $j$ corresponding vertices, the remaining set sequentially spans the projection obtained from $F$ by fixing the $2j$ coordinates of these endings at the common values of the remaining vertices.
If the first vertex is prescribed, the remaining set admits a spanning order beginning with this vertex.
\end{claim}

\begin{claimproof}
We first choose a spanning order whose first vertex will not be deleted. For $\widehat N_m$, any order beginning with the prescribed vertex has this property, since each vertex to be deleted occurs last in some such order.
For $N_m$, the first two vertices of a spanning order cannot both be deleted, as otherwise they would differ in all four coordinates of their endings. If necessary, we interchange these two vertices. This does not affect their span, so the resulting order is still a spanning order.

Now each vertex to be deleted frees both coordinates of its ending, since all the other vertices agree in these coordinates. Thus it frees no other coordinate.
For each of the other free coordinates of $F$, we consider the first vertex that differs from the initial vertex in that coordinate. Since it frees this coordinate, it is not deleted.
It follows that after we delete the $j$ vertices, each remaining vertex after the first frees the same pair of coordinates as before. These pairs account for all $2m-2j$ remaining coordinates, which proves the claim.
\end{claimproof}

We now evaluate the $j$th term in the inclusion--exclusion formula. We first choose $j$ disjoint pairs of coordinates and then count the objects for which all $j$ pairs are endings. The number of ways to choose the pairs is $(2m)!/((2m-2j)!\,2^j j!)$.
We have $q^{2j}$ choices for the common values on these pairs.
By Claim \ref{cl:delete}, we have $N_{m-j}$ choices for the remaining set in the first count and $\widehat N_{m-j}$ choices for the remaining set together with a possible first vertex in the second count.
Each deleted vertex has $(q-1)^2$ choices on its own pair, agrees with the common values on the other prescribed pairs, and has $q^{2m-2j}$ choices elsewhere.

Conversely, we may append the $j$ chosen vertices in any order to a spanning order of the remaining set, starting with $v$ in the second count. Thus we can arrange for any one of the prescribed pairs to be freed last.
For a given collection of $j$ pairs, the original set uniquely determines the common values and the $j$ deleted vertices. Hence we count each admissible object, either $S$ or $(S,v)$, exactly once for this collection. It follows that an object with $e$ endings occurs exactly $\binom ej$ times in the sum over all collections of $j$ pairs.
Since every object counted by $Z_m$ has at least one ending, it follows from the inclusion--exclusion principle that
\[
Z_m=\sum_{j=1}^m(-1)^{j+1}
\frac{(2m)!\,\beta^j}{(2m-2j)!\,j!}\,
q^{2j+2j(m-j)}Z_{m-j}.
\]

To solve this recurrence, we let $u_m=Z_m/((2m)!(q\beta)^m q^{m^2})$.
Dividing the recurrence by $(2m)!(q\beta)^m q^{m^2}$ and using $2j+2j(m-j)+(m-j)^2-m^2-j=-j(j-1)$, we obtain
\[
\sum_{j=0}^m\frac{(-1)^j u_{m-j}}{j!\,q^{j(j-1)}}=0
\quad\text{for }m\ge2.
\]
We observe that the left hand side is the coefficient of $z^m$ in $f_q(z)\sum_{i\ge0}u_i z^i$. Thus all coefficients of degree at least two vanish, while the constant and linear coefficients are $1$ and $u_1-1$, respectively.
Since $u_1=1/2$ for $N_m$ and $u_1=1$ for $\widehat N_m$, it follows that
\[
\sum_{m\ge0}u_m z^m=\frac{P(z)}{f_q(z)},
\]
where $P(z)=1-z/2$ for $N_m$ and $P(z)=1$ for $\widehat N_m$.

It remains to estimate $u_m$. To this end, we locate the zero of $f_q$ of smallest modulus.
The ratio test shows that $f_q$ is entire.
We take $R=1+1/q$.
For $|z|=R$ and $j\ge2$, the ratio of successive terms in absolute value, starting with the term of index $j$, is $R/((j+1)q^{2j})\le1/32$.
Comparing the tail of the series with a geometric series, we obtain
\[
|f_q(z)-(1-z)|\le\frac{R^2}{2q^2}\frac{32}{31}
\le\frac{18}{31q}<\frac1q\le |1-z|.
\]
By Rouch\'e's theorem, $f_q$ has exactly one zero in $|z|<R$, counted with multiplicity.
Since the first two terms of $f_q(1)$ cancel, the alternating series estimate implies that $f_q(1)>0$. On the other hand, the preceding inequality yields $f_q(R)<0$. It follows that the unique zero is real and simple and belongs to $(1,R)$.
Thus this zero is $\lambda_q$ and we have $f_q'(\lambda_q)<0$.

Since $P(\lambda_q)\ne0$, $P(z)/f_q(z)$ has a simple pole at $\lambda_q$ with residue $P(\lambda_q)/f_q'(\lambda_q)$.
Subtracting $P(\lambda_q)/(f_q'(\lambda_q)(z-\lambda_q))$ from this quotient, we obtain a function analytic in a neighbourhood of the closed disc $|z|\le R$.
We expand the subtracted term at the origin and apply Cauchy's coefficient estimate on $|z|=R$ to the remaining function. This yields
\[
u_m=-\frac{P(\lambda_q)}{\lambda_q f_q'(\lambda_q)}\,\lambda_q^{-m}+O(R^{-m}).
\]
Since $\lambda_q<R<2$, we have $P(\lambda_q)>0$ in both cases. Recalling that $f_q'(\lambda_q)$ is negative, we obtain $u_m\asymp\lambda_q^{-m}$. As $Z_m>0$, we may choose the implicit constants to cover all $m\ge0$. The result now follows from the definition of $u_m$ and the identity $\gamma=q\beta/\lambda_q$.
\end{proof}

\subsection{The expected number of sequentially spanning sets}\label{subsec:expectation}

We next apply Lemma \ref{lem:counts} to estimate the expected number of subsets of $A$ that sequentially span a projection of a prescribed dimension.
Here and in Sections \ref{sec:h-lower} and \ref{sec:h-upper}, let $s=\sqrt d$.
Since $\gamma=q\beta/\lambda_q$ and $\beta=(q-1)^2/2$, we have $q^4/\gamma=2q^3\lambda_q/(q-1)^2$.
Thus, with $p_*$ as in the introduction, we take
\begin{equation}\label{eq:p}
p=p_*y,\quad \text{where}\quad
p_*=\frac{q^4}{\gamma d^2}\,q^{-2s}
\quad\text{and}\quad 1\le y\le2.
\end{equation}

\begin{lemma}\label{lem:mean}
Let $u$ be a fixed nonnegative integer and let $\ell=\lceil s\rceil+u$.
For $p$ as in \eqref{eq:p} and sufficiently large $d$, the expected number of subsets of $A$ that sequentially span a projection of dimension $2\ell$ is of order $d^{-2}y^s$, uniformly for $1\le y\le2$, with constants depending only on $q$ and $u$.
\end{lemma}

\begin{proof}
We first choose the $2\ell$ free coordinates and then fix the values of all remaining coordinates. Thus there are $\binom d{2\ell}q^{d-2\ell}$ projections of dimension $2\ell$.
For each such projection, we have $N_\ell$ choices for a sequentially spanning set. Each of these sets has $\ell+1$ vertices and is therefore contained in $A$ with probability $p^{\ell+1}$. Since each set $S$ uniquely determines its projection $H(S)$, no set is counted twice.
It follows from linearity of expectation and Lemma \ref{lem:counts} that the required expectation is
\begin{align*}
\binom d{2\ell}q^{d-2\ell}N_\ell p^{\ell+1}
&\asymp (d)_{2\ell}q^{d-2\ell+\ell^2}\gamma^\ell p^{\ell+1}\\
&=\frac{q^4}{\gamma}\frac{(d)_{2\ell}}{d^{2\ell}}\,
d^{-2}q^{(\ell-s)^2+2(\ell-s)}y^{\ell+1},
\end{align*}
where the last equality follows from \eqref{eq:p} and $s^2=d$.
Since $\ell=\sqrt d+O_u(1)$, we have
\[
1\ge\frac{(d)_{2\ell}}{d^{2\ell}}
=\prod_{j=0}^{2\ell-1}\left(1-\frac jd\right)
\ge\left(1-\frac{2\ell-1}{d}\right)^{2\ell}.
\]
As the last expression tends to $e^{-4}$, we have $(d)_{2\ell}/d^{2\ell}\asymp1$.
Furthermore, since $u\le\ell-s<u+1$ and $1\le y\le2$, we obtain
\[
q^{(\ell-s)^2+2(\ell-s)}\asymp_u 1
\quad\text{and}\quad
y^{\ell+1}=y^s y^{\ell-s+1}\asymp_u y^s.
\]
Substituting these estimates into the expression for the expectation, we obtain the desired bound.
\end{proof}

\section{The lower bound on Hamming graphs}\label{sec:h-lower}

Throughout this section, we take $p$ as in \eqref{eq:p} and let $L=\lceil2s\rceil$, where $s=\sqrt d$. We assume that $d$ is sufficiently large that $L\le d$. Let $\mathcal E$ denote the event that $A$ percolates in $K_q^{\square d}$. To prove the lower bound on $p_\eta$, we shall derive an upper bound on $\Prob_p(\mathcal E)$.

We first suppose that $\mathcal E$ occurs. By Lemma \ref{lem:merge}, we may choose a sequence of merges starting with the singleton projections $\{v\}$, $v\in A$, and ending with $K_q^{\square d}$.
Let $U$ and $V$ be the two projections involved in the first merge that produces a projection of dimension at least $L$.
By the choice of this merge, both $U$ and $V$ have dimension less than $L$. Moreover, we may choose disjoint subsets of $A$ spanning them.
Indeed, we start with each singleton spanned by itself and replace the two corresponding spanning sets by their union whenever we merge two projections.
In this way, the spanning sets of the current projections remain pairwise disjoint.

\subsection{Minimal spanning sets}\label{subsec:h-lower}

Before estimating the probability that such a pair exists, we consider a single projection of dimension less than $L$.
A subset $S$ of a projection $F$ is called a \emph{minimal spanning set} of $F$ if $[S]_2=F$ and no proper subset of $S$ spans $F$.
For a fixed projection $F$ of dimension $k$, let
\[
W_k=\sum_S p^{|S|},
\]
where the sum is over all minimal spanning sets of $F$.
Since all projections of dimension $k$ are isomorphic to $K_q^{\square k}$, the value of $W_k$ does not depend on our choice of $F$.
If $F$ is internally spanned by $A$, then $A\cap F$ contains a minimal spanning set of $F$. Hence, by the union bound, we have
\[
\Prob_p([A\cap F]_2=F)
\le\sum_S\Prob_p(S\subseteq A)
=\sum_S p^{|S|}=W_k.
\]

We first compare $W_k$ with the count in Lemma \ref{lem:counts}. For this purpose, suppose that $S$ spans a projection $F$.
By Lemma \ref{lem:merge}, we can obtain $F$ from the $|S|$ singleton projections in $|S|-1$ merges.
Initially the sum of the dimensions of the projections is zero, and by \eqref{eq:dimension} each merge increases this sum by at most two. It follows that $\dim F\le2(|S|-1)$.
In particular, every spanning set of a projection of dimension $2m$ has at least $m+1$ vertices.
Since a sequentially spanning set has exactly $m+1$ vertices, it is minimal. We thus have $W_{2m}\ge N_mp^{m+1}$.
In view of Lemma \ref{lem:counts}, the following lemma shows that this lower bound is of the correct order whenever $2m\le L$. We treat odd dimensions at the same time.

\begin{lemma}\label{lem:small}
For $k\ge0$, let $w_k=k!\,\gamma^{k/2}q^{k^2/4}p^{k/2+1}$.
For $p$ as in \eqref{eq:p} and sufficiently large $d$, we have $W_k\le Cw_k$ for every $0\le k\le L$.
\end{lemma}

\begin{proof}
Let $B_k=W_k/w_k$.
Since $B_0=1$, it suffices to find an upper bound on $B_k$ independent of $k$ and $d$.
We first derive a recurrence for $B_k$ by considering the last merge. If the last few merges each add a single vertex at distance two, we may count the same set in many different orders. To avoid counting these orders separately, we shall use $\widehat N_m$ to count all the vertices added in these merges at once.

We fix $1\le k\le L$ and let $S$ be a minimal spanning set of a projection $F$ of dimension $k$.
We choose a sequence of merges as in Lemma \ref{lem:merge} and let $U$ and $V$ be the two projections in the last merge.
By the partition argument in Subsection \ref{subsec:counts}, the merges preceding the last one partition $S$ into two sets $S_1$ and $S_2$ such that
\[
S=S_1\cup S_2,\quad [S_1]_2=U,\quad [S_2]_2=V
\quad \text{and} \quad [U\cup V]_2=F.
\]
We claim that $S_1$ is a minimal spanning set of $U$. Otherwise, some proper subset $S'_1$ of $S_1$ would span $U$. We would then have $[S'_1\cup S_2]_2=[U\cup V]_2=F$, contrary to the minimality of $S$. Similarly, $S_2$ is a minimal spanning set of $V$.
For the same reason, neither $U$ nor $V$ can be equal to $F$, as otherwise a proper subset of $S$ would span $F$.

Let $i=\dim U$, $j=\dim V$, $t=|D(U)\cap D(V)|$ and $\rho=\dist(U,V)$.
By symmetry, we may assume that $0\le j\le i<k$. It follows from \eqref{eq:dimension} that $k=i+j-t+\rho$, where $0\le t\le j$ and $0\le\rho\le2$.
To count the possible pairs, we follow the proof of Lemma 5.1 of Kang, Missethan, and Schmid \cite{KMS}. We partition the $k$ free coordinates of $F$ into four classes according as they are free only in $U$, only in $V$, in both, or in neither.
The four classes have sizes $i-t$, $j-t$, $t$ and $\rho$, respectively.
For each coordinate in either of the first two classes, we have $q$ choices for the fixed value. For each coordinate in the last class, we have $q(q-1)$ choices for the two distinct fixed values.
It follows that the number of ordered pairs $(U,V)$ with these parameters satisfying $[U\cup V]_2=F$ is
\[
\frac{k!}{(i-t)!(j-t)!t!\rho!}\,
q^{i+j-2t}\bigl(q(q-1)\bigr)^\rho.
\]
When $i=j$, both orders are counted, which is harmless for an upper bound.
We now fix $(U,V)$ and let $S_1$ and $S_2$ range over the minimal spanning sets of $U$ and $V$, respectively. Since the two sets in the partition of $S$ are disjoint, we may first factor their weights and then drop the disjointness condition. Thus
\[
\sum_{S_1\cap S_2=\varnothing}p^{|S_1\cup S_2|}
=\sum_{S_1\cap S_2=\varnothing}p^{|S_1|}p^{|S_2|}
\le W_iW_j.
\]
Summing over all possible pairs of projections and dividing by $w_k$, we obtain
\begin{equation}\label{eq:rec}
B_k\le\sum_{i,j,t,\rho} a_{i,j,t,\rho} B_i B_j,
\end{equation}
where the sum is over the parameters specified above and $a_{i,j,t,\rho}$ is the number of ordered pairs $(U,V)$ multiplied by $w_iw_j/w_k$.
To estimate the coefficients in this recurrence, we let $\delta=2+t-\rho$.
Then $\delta\ge t$ and $i+j=k+\delta-2$.
Substituting the definition of $w_k$ and noting that $i^2+j^2-k^2=2k(t-\rho)+(t-\rho)^2-2ij$, we obtain
\[
a_{i,j,t,\rho}=
\frac{(i)_t(j)_t}{t!\rho!}(q-1)^\rho\gamma^{(\delta-2)/2}
(pq^k)^{\delta/2}q^{-t+(t-\rho)^2/4-ij/2}.
\]
Since $(t-\rho)^2\le t^2+\rho^2\le ij+4$, the last power of $q$ is at most $q^{1-ij/4}$.
Furthermore, if $t\ge1$, then $j\le i$ and $ij\ge it$. Thus
\[
(i)_t(j)_t q^{-ij/8}\le (i^2 q^{-i/8})^t\le C^t,
\]
since $n^2q^{-n/8}$ is bounded for $n\ge1$.
When $t=0$, the left hand side is at most one.
As $k\le L$, it follows from \eqref{eq:p} that $pq^k\le 2q^5/(\gamma d^2)$.
Combining these estimates and using $t\le\delta$, we obtain a constant $C_0\ge1$ such that
\begin{equation}\label{eq:join}
a_{i,j,t,\rho}\le C_0(C_0/d)^\delta q^{-ij/8}.
\end{equation}
We first use this estimate to obtain an exponential bound on $B_k$. We shall apply this bound to the smaller of the two projections.

\begin{claim}\label{cl:exp}
There is a constant $D\ge1$ such that $B_k\le D^k$ for $0\le k\le L$ and sufficiently large $d$.
\end{claim}

\begin{claimproof}
For fixed $k$ and $j$, there are at most $3(j+1)$ choices for $(t,\rho)$, each of which determines $i$.
Since $i\ge j$, it follows that
\[
\sum_{i,j,t,\rho}q^{-ij/8}\le 3\sum_{j\ge0}(j+1)q^{-j^2/8}=:C_1<\infty.
\]
We choose $D\ge1$ with $D^2\ge C_0C_1$ and take $d\ge C_0D$.
We prove the claim by induction on $k$. The case $k=0$ follows from $B_0=1$. Now we suppose that $1\le k\le L$ and that the claim holds for all smaller indices.
Since $i,j<k$ and $i+j=k+\delta-2$, it follows from \eqref{eq:rec}, \eqref{eq:join} and the induction hypothesis that
\[
B_k\le C_0D^{k-2}\sum_{i,j,t,\rho}(C_0D/d)^\delta q^{-ij/8}
\le C_0C_1 D^{k-2}\le D^k,
\]
as required.
\end{claimproof}

We now explain why \eqref{eq:rec} alone does not yield a uniform bound. For $k\ge2$, the only term with $\delta=0$ and $ij=0$ corresponds to adding a single vertex at distance two.
Its coefficient is $q\beta/\gamma=\lambda_q>1$. Hence each successive application of \eqref{eq:rec} to such a merge would introduce another factor of $\lambda_q$.

We deal first with the remaining terms.
For $1\le b\le L$, we denote by $T_b$ the sum of $p^{|S|}$ over all minimal spanning sets $S$ of a fixed projection of dimension $b$ that admit a sequence of merges with $(j,\rho)\ne(0,2)$ at the last step. Here $j$ is the smaller of the two dimensions and $\rho$ is the distance between the projections.
Let $T_0=p$ and $M_k=\max_{0\le i\le k}B_i$.

\begin{claim}\label{cl:other}
For $1\le b\le L$, we have $T_b/w_b\le C(d^{-1}+e^{-cb})M_{b-1}$.
\end{claim}

\begin{claimproof}
By the definition of $T_b$, we may bound $T_b/w_b$ from above by restricting the sum in \eqref{eq:rec} with $k=b$ to the terms for which $(j,\rho)\ne(0,2)$.
If $j=0$, then $t=0$ and $\rho=1$, since $i<b$.
In this case, $\delta=1$ and $B_0=1$. Hence, by \eqref{eq:join}, the contribution of this term is at most $CM_{b-1}/d$.

We now suppose that $j\ge1$. By the definition of $M_{b-1}$ and Claim \ref{cl:exp}, we have $B_i\le M_{b-1}$ and $B_j\le D^j$, respectively.
Since $i\ge j$ and $b\le2i+2$, we have
\[
q^{-ij/8}\le q^{-j^2/16}q^{-(b-2)/32}.
\]
As in the proof of the preceding claim, for each $j$ we have at most $3(j+1)$ choices for the remaining parameters.
It follows from \eqref{eq:join} that the total contribution from $j\ge1$ is at most
\[
C M_{b-1}q^{-(b-2)/32}\sum_{j\ge1}(j+1)D^j q^{-j^2/16}
\le C e^{-cb}M_{b-1}. \qedhere
\]
\end{claimproof}

It remains to deal with successive additions of single vertices at distance two. We fix a sequence of merges for $S$ and work backwards from the last merge.
Whenever $(j,\rho)=(0,2)$, we remove the singleton. If the other projection has positive dimension, we continue with the merge that produced it.
If both projections are singletons, we may remove either one.
We stop when we reach a singleton or a merge with $(j,\rho)\ne(0,2)$.
Let $m$ be the number of vertices we remove.
Since each removal decreases the dimension by two, the remaining projection has dimension $b=k-2m$.
By the minimality argument above, the remaining vertices form a minimal spanning set of this projection. Our stopping rule ensures that this set contributes to $T_b$.

We first choose the free coordinates of the remaining projection in $\binom{k}{b}$ ways.
The vertices of the remaining projection have a common restriction $v\in[q]^{2m}$ to the other $2m$ free coordinates of $F$.
To see how to count the removed vertices, we restore them in reverse order. Each of them frees a new pair of these $2m$ coordinates.
It follows that their restrictions to these coordinates are distinct and, together with $v$, form a set that sequentially spans $K_q^{\square 2m}$ with first vertex $v$. Thus we have $\widehat N_m$ choices for the set of restrictions together with $v$.
Since $v$ determines the fixed values of the remaining projection in $F$, it remains to choose the entries of the $m$ removed vertices in the $b$ free coordinates. As the $m$ restrictions are distinct, we have $q^{bm}$ choices, independently of the order of restoration.
Although different sequences of merges may describe the same set, every minimal spanning set of $F$ occurs at least once. We therefore obtain
\[
W_k\le\sum_{b+2m=k}\binom{k}{b} T_b\,q^{bm}\widehat N_m p^m.
\]
Dividing by $w_k$, we see that the coefficient of $T_b/w_b$ satisfies
\[
\binom{k}{b}\frac{w_b q^{bm}\widehat N_m p^m}{w_k}
=\frac{\widehat N_m}{(2m)!\,\gamma^m q^{m^2}}\le C,
\]
where the equality follows from $k=b+2m$ and $k^2/4=b^2/4+bm+m^2$, and the inequality follows from Lemma \ref{lem:counts}.
In particular, we have bounded this coefficient independently of the number of vertices removed.

Since $T_0/w_0=1$, we need only apply Claim \ref{cl:other} to bound $T_b/w_b$ for $b\ge1$. We extend the sum to all $1\le b\le k$. The resulting upper bound on $B_k$ is nondecreasing in $k$ and hence also bounds $M_k$. Thus there exist constants $C\ge1$ and $c>0$ depending only on $q$ such that, for every $0\le k\le L$,
\[
M_k\le C+C\sum_{b=1}^k(d^{-1}+e^{-cb})M_{b-1}.
\]
Let $U_k$ denote the right hand side of this inequality.
We have $U_0=C$. Since $M_{k-1}\le U_{k-1}$, it follows that $U_k-U_{k-1}\le C(d^{-1}+e^{-ck})U_{k-1}$.
Iterating this inequality and using $1+x\le e^x$, we conclude that
\[
M_k\le U_k\le C\prod_{b=1}^k\bigl(1+C(d^{-1}+e^{-cb})\bigr)
\le C\exp\left(\frac{CL}{d}+C\sum_{b\ge1}e^{-cb}\right)=O(1).
\]
This completes the proof of Lemma \ref{lem:small}.
\end{proof}

\subsection{The first large projection}

We are now ready to apply Lemma \ref{lem:small} to the first merge that produces a projection of dimension at least $L$.

\begin{lemma}\label{lem:lower}
For $p$ as in \eqref{eq:p} and sufficiently large $d$, we have $\Prob_p(\mathcal E)\le Cd^{-2}y^s$.
\end{lemma}

\begin{proof}
We suppose that $A$ percolates and consider the first merge that produces a projection of dimension at least $L$.
Let $U$ and $V$ be the two projections in this merge, with dimensions $i$ and $j$, respectively, where $0\le j\le i<L$.
By \eqref{eq:dimension}, $i+j\ge L-2$.
As we observed at the beginning of this section, $U$ and $V$ are spanned by disjoint subsets of $A$. By taking a minimal spanning set in each of these subsets, we obtain disjoint minimal spanning sets of the two projections.

We have $\binom di q^{d-i}$ choices for $U$.
To count the possible choices for the second projection, we use the fact that $\dist(U,V)\le2$. Thus we may choose vertices $x\in U$ and $z\in V$ with $\dist(x,z)\le2$.
Once we have chosen $x$ and $z$, it suffices to specify the $j$ free coordinates of $V$. Since each possible $V$ arises at least once in this way, we have at most $q^i(1+d(q-1)+\binom d2(q-1)^2)\binom dj$ choices.
For each fixed pair $(U,V)$, it follows as in the proof of Lemma \ref{lem:small} that the probability that $A$ contains disjoint minimal spanning sets of $U$ and $V$ is at most $W_iW_j$.
It follows from the union bound, Lemma \ref{lem:small} and $(d)_k\le d^k$ that
\[
\Prob_p(\mathcal E)\le Cq^d d^2\sum_{i,j}\binom di\binom dj W_iW_j
\le Cq^d d^2p^2\sum_{i,j}(d\sqrt{\gamma p})^{i+j}q^{(i^2+j^2)/4},
\]
where both sums are over the dimensions specified above.

To estimate the last sum, we let $v=2s-i$.
Since $L-2-j\le i<L=\lceil2s\rceil$ and $i\ge j$, we have $0<v\le j+2$ and $v\le2s-j$.
By \eqref{eq:p}, $d\sqrt{\gamma p}=q^{2-s}\sqrt y$ and $q^dd^2p^2=(q^4/\gamma)^2d^{-2}q^{d-4s}y^2$.
Substituting these identities into the preceding bound, we see that the contribution of a fixed pair $(i,j)$ is at most
\[
Cd^{-2}y^{2+(i+j)/2}q^{v^2/4-2v+j^2/4-sj+2j}.
\]
Indeed, $d-4s+(2-s)i+i^2/4=v^2/4-2v$ since $d=s^2$.
By the two bounds on $v$, we have $v(v-8)\le vj\le j(2s-j)$. Hence the exponent of $q$ is at most $-sj/2+2j$.
Moreover, $y^{2+(i+j)/2}\le4y^s2^{j/2}$ since $1\le y\le2$ and $i<2s$.
Combining these bounds and using $2^{j/2}\le q^{j/2}$, we see that the contribution of $(i,j)$ is at most $Cd^{-2}y^s q^{-sj/3}$ for $s\ge15$.
For each $j$, there are at most $j+2$ choices for $i$, since $L-2-j\le i\le L-1$.
Summing over $j$ and noting that $\sum_{j\ge0}(j+2)q^{-sj/3}=O(1)$, we obtain the desired bound.
\end{proof}

\section{The upper bound on Hamming graphs}\label{sec:h-upper}

We retain the notation in \eqref{eq:p}. To prove the upper bound on $p_\eta$, we first use the second moment method to find an internally spanned projection. For this purpose, we need to count pairs of sequentially spanning sets with a prescribed intersection size. We then estimate the probability that the infection spreads from such a projection to the whole graph.
\subsection{Intersections of sequentially spanning sets}\label{subsec:pairs}

We fix an integer $\ell\ge1$ with $2\ell\le d$.
Let $S$ and $T$ be distinct sets, each of which sequentially spans a projection of dimension $2\ell$.
If $S$ and $T$ are disjoint, then the events $S\subseteq A$ and $T\subseteq A$ are independent. Hence it suffices to consider pairs with $B=S\cap T\ne\varnothing$.
Let $m=|S\setminus T|=|T\setminus S|$, so that $1\le m\le\ell$. For a given $S$, we count the possible choices for the second set by first deleting $m$ vertices to obtain $B$ and then extending $B$ to $T$.
The number of possible extensions depends on the size of $D(B)$. We therefore need to know which coordinates still vary after we delete $m$ vertices from $S$.

We observe that a coordinate belongs to $D(B)$ if, for every $x\in[q]$, more than $m$ vertices of $S$ differ from $x$ in that coordinate. Indeed, after deleting $m$ vertices, we cannot have all the remaining entries equal to $x$. The following lemma shows that many sequentially spanning sets have this property in the coordinates freed sufficiently early in a spanning order.

Let $F$ be a projection of dimension $2\ell$.
For a spanning order $a_0,\ldots,a_\ell$ of a set that sequentially spans $F$, let $P_i$ denote the pair of coordinates freed when $a_i$ is added, $1\le i\le\ell$.

\begin{lemma}\label{lem:tail}
There is an integer $K\ge2$ depending only on $q$ such that at least half of the $N_\ell$ sets that sequentially span $F$ admit a spanning order with the following property.
For each $1\le i\le\ell-K$, each coordinate in $P_i$, and each $x\in[q]$, more than $(\ell-i)/K$ of the vertices $a_{i+1},\ldots,a_\ell$ differ from $x$ in that coordinate.
\end{lemma}

\begin{proof}
We shall bound the number of sets that admit at least one spanning order violating the stated condition.
To this end, we fix $1\le i\le\ell-K$ and let $t=\ell-i$, $b=t+1$ and $a=i-1=\ell-b$.
We observe that whether the condition fails at $i$ depends only on the projection spanned by $a_0,\ldots,a_{i-1}$ and on the ordered vertices $a_i,\ldots,a_\ell$. Thus we may count the first $a+1$ vertices as a set and keep only the last $b$ vertices in order.
In this way, we count every set admitting a violating order at least once.

Since the first $a+1$ vertices sequentially span a projection of dimension $2a$ in $F$, we have $\binom{2\ell}{2b}q^{2b}N_a$ choices for this set.
These vertices have a common restriction to the $2b$ coordinates that are still fixed.
This restriction, followed by the restrictions of $a_i,\ldots,a_\ell$, forms a sequentially spanning sequence in $K_q^{\square 2b}$.
By symmetry, each of the $q^{2b}$ vertices occurs equally often as the first vertex of such a sequence.
Applying Lemma \ref{lem:orders} with $n=2b$ and dividing by $q^{2b}$, we obtain $(2b)!\beta^b q^{b(b-1)}$ choices for the sequence with its first vertex prescribed.
Finally, we may choose the entries of the last $b$ vertices in the $2a$ free coordinates in $q^{2ab}$ ways. Hence the total number of choices is at most
\[
\binom{2\ell}{2b}q^{2b}N_a(2b)!\beta^b q^{b(b-1)+2ab}
\le C N_\ell (q\beta/\gamma)^b=C N_\ell\lambda_q^b,
\]
where the inequality follows from Lemma \ref{lem:counts} and the identity $a^2+2b+b(b-1)+2ab=\ell^2+b$.

We next estimate the proportion of these choices for which the condition fails. To do so, we fix the successive pairs of coordinates freed by the last $b$ vertices and consider one coordinate in $P_i$.
Once this coordinate is free, we may choose the entries of $a_{i+1},\ldots,a_\ell$ in this coordinate arbitrarily. Thus all $q^t$ strings of length $t$ occur equally often.
For fixed $x\in[q]$ and any $0<z<1$, the proportion of strings differing from $x$ in at most $t/K$ positions is
\[
q^{-t}\sum_{j=0}^{\lfloor t/K\rfloor}\binom tj(q-1)^j
\le\left(\frac{1+(q-1)z}{qz^{1/K}}\right)^t,
\]
where we have used the binomial theorem and the fact that $z^j\ge z^{t/K}$ for $j\le t/K$.
We take $z=1/(4(q-1))$. It follows from Lemma \ref{lem:counts} that $\lambda_q(1+(q-1)z)/q<15/16$ for $q\ge2$.
Since $z^{1/K}\to1$ as $K\to\infty$, we may choose $K$ sufficiently large that $\lambda_q(1+(q-1)z)/(qz^{1/K})\le31/32$.

Recalling that $b=t+1$, we sum over the two coordinates in $P_i$, the $q$ possible values of $x$ and all $t\ge K$. We find that at most $2q C\lambda_q N_\ell\sum_{t\ge K}(31/32)^t$ sets admit a spanning order violating the condition.
Increasing $K$ if necessary, we may assume that this number is at most $N_\ell/2$. This proves the lemma.
\end{proof}

Let $\calG$ be the family of all sets in $K_q^{\square d}$ that sequentially span a projection of dimension $2\ell$ and admit a spanning order as in Lemma \ref{lem:tail}.
For each $S\in\calG$, we fix one such order.
For a nonempty set $B\subseteq[q]^d$, let $\mathcal C(B)$ denote the family of all sets $T\supseteq B$ that sequentially span a projection of dimension $2\ell$.

In Lemma 27 of their preprint, Balogh, Bollob\'as, and Morris \cite{BBM} bounded the number of ways to extend a fixed $B$ to such a set $T$ in the hypercube.
In our setting, we need to sum $|\mathcal C(B)|$ over all sets $B$ obtained by deleting $m$ vertices from a fixed $S\in\calG$. Applying the same bound to each $B$ would introduce an extra factor of $\binom{\ell+1}{m}$. We avoid this factor in the following lemma by taking $|D(B)|$ into account.

\begin{lemma}\label{lem:pairs}
Suppose that $2\ell\le d$ and $\ell\le2\sqrt d$.
For every $S\in\calG$ and $1\le m\le\ell$, we have
\[
\sum_{\substack{B\subseteq S\\|B|=\ell+1-m}}|\mathcal C(B)|
\le C^m d^{2m}q^{2\ell m-m(m+1)}.
\]
\end{lemma}

\begin{proof}
We fix a set $B$ occurring in the sum and let $T\in\mathcal C(B)$.
For each such pair $(B,T)$, we fix one spanning order $v_0,\ldots,v_\ell$ of $T$ and let $a$ be the least index such that $v_a\in B$.
Since $|T\setminus B|=m$, we have $0\le a\le m$.
Our aim is to keep the initial segment $v_0,\ldots,v_a$ and reorder the remaining vertices in such a way that we need only specify the vertices outside $B$.
At each step, we call an unused vertex of $T$ \emph{available} if its distance from the projection spanned by the vertices already chosen is at most two.

\begin{claim}\label{cl:order}
Starting with any nonempty initial segment of the chosen order, we may successively append any available vertex of $T$ until we obtain a spanning order.
\end{claim}

\begin{claimproof}
As long as some vertex is unused, the first such vertex in the original order is available. Indeed, the current projection contains the span of all its predecessors. Thus we can continue until we have chosen every vertex of $T$.
By Lemma \ref{lem:merge} and \eqref{eq:dimension}, each step after the first vertex increases the dimension by at most two.
Since the final dimension is $2\ell$ and there are exactly $\ell$ such steps, the dimension must increase by two at every step. This proves the claim.
\end{claimproof}

We now complete the initial segment $v_0,\ldots,v_a$ as follows.
Whenever a vertex of $B$ is available, we take the first such vertex in lexicographic order.
Otherwise, we choose an available vertex of $T\setminus B$.
It follows from Claim \ref{cl:order} that this procedure produces a spanning order. Once we fix $B$ and the initial segment, the lexicographic rule ensures that the list of vertices chosen outside $B$ determines the entire order.

To bound the number of completions, we suppose that $j$ vertices of $T\setminus B$ remain to be chosen.
Since each of them will free two coordinates, the current dimension is at most $2\ell-2j$.
To specify the next vertex outside $B$, we choose two fixed coordinates, a value different from the fixed value in each of them, and arbitrary values in the current free coordinates.
Hence we have at most $(q-1)^2d^2q^{2\ell-2j}$ choices.
If $b$ vertices outside $B$ remain to be specified, we multiply these bounds to see that the number of completions is at most
\[
J_b=\prod_{j=1}^{b}(q-1)^2d^2q^{2\ell-2j}
=(q-1)^{2b}d^{2b}q^{2\ell b-b(b+1)}.
\]

We now consider two cases according to the value of $a$.

\begin{proofcases}
\proofcase{$a\ge1$.} We have at most $\ell+1$ choices for $v_a\in B$.
By symmetry, each vertex of $K_q^{\square d}$ occurs equally often as the last vertex of a sequentially spanning sequence $v_0,\ldots,v_a$.
Applying Lemma \ref{lem:orders} and dividing by $q^d$, we obtain $(d)_{2a}\beta^a q^{a(a-1)}$ choices for $v_0,\ldots,v_a$ with $v_a$ prescribed.
As $v_0,\ldots,v_{a-1}$ all lie outside $B$, we still have to specify $m-a$ vertices of $T\setminus B$.
Thus, for fixed $a$ and $B$, the number of choices for $T$ is at most
\[
(\ell+1)d^{2a}\beta^a q^{a(a-1)}J_{m-a}
=(\ell+1)2^{-a}q^{-2a(\ell-m)}J_m.
\]
We sum over $a$ and use the facts that $\sum_{a=1}^m2^{-a}\le1$ and $q\ge2$. Since there are at most $2^{\ell+1}$ choices for $B$, the total contribution in this case is at most
\[
2^{\ell+1}(\ell+1)2^{-2(\ell-m)}J_m
=2(\ell+1)2^{-\ell}4^mJ_m\le2\cdot4^mJ_m.
\]

\proofcase{$a=0$.} We have $v_0\in B$.
Let $h=|D(B)|-2(\ell-m)$ and $\theta=2\ell/d$.
Each of the $\ell-m$ vertices of $B$ occurring after $v_0$ frees two coordinates in which it differs from $v_0$.
These pairs are disjoint and all lie in $D(B)$.
Since $D(B)\subseteq D(T)$ and $|D(T)|=2\ell$, it follows that $0\le h\le2m$.

We first suppose that $h=0$. We claim that the subsequence consisting of the vertices of $B$ sequentially spans $H(B)$.
Let $b_0=v_0,b_1,\ldots,b_{\ell-m}$ be this subsequence and let $H_i=H(\{b_0,\ldots,b_i\})$ for $0\le i\le\ell-m$.
For $i\ge1$, the two coordinates freed by $b_i$ in the original order are fixed in $H_{i-1}$ and free in $H_i$, so $\dim H_i-\dim H_{i-1}\ge2$.
Since the sum of these $\ell-m$ increments is $|D(B)|=2(\ell-m)$, each increment is exactly two.
Thus $\dist(b_i,H_{i-1})=2$ for every $1\le i\le\ell-m$, as claimed.
We may therefore start with this subsequence and then append the vertices of $T\setminus B$ in their original order.
Indeed, at each step the current projection contains all predecessors of the next vertex in the original order, so the dimension increases by at most two.
As the dimension must still increase by $2m$ in $m$ steps, each increase is again exactly two.
Thus we may start directly from $H(B)$, which is determined by $B$ alone. It follows that we have at most $J_m$ completions, with no additional factor for the choice of $v_0$.

We now suppose that $h\ge1$. We choose $v_0\in B$ and follow the lexicographic rule described above.
The vertices of $B$ free exactly $2(\ell-m)$ coordinates of $D(B)$. Hence, by the definition of $h$, precisely $h$ of the $2m$ coordinates freed by vertices outside $B$ belong to $D(B)$.
We list these $2m$ coordinates in order of appearance, placing the two coordinates in each pair in increasing order, and mark the $h$ positions corresponding to $D(B)$.
We can mark these positions in at most $2^{2m}$ ways.
At each marked position, we have at most $|D(B)|\le2\ell$ choices for the coordinate. Thus we may replace the corresponding factor $d$ in $J_m$ by $2\ell$, gaining a factor of $\theta=2\ell/d$ for each marked position.
Combining these estimates, we see that for fixed $B$ and $a=0$ the number of completions is at most
\begin{equation}\label{eq:mark}
4^m J_m
\begin{cases}
1,& h=0,\\
(\ell+1)\theta^h,& h\ge1.
\end{cases}
\end{equation}

It remains to sum \eqref{eq:mark} over $B$.
If $m>\ell/(2K)$, then $2^{\ell+1}(\ell+1)\le C^m$ bounds the number of choices for $B$ and $v_0$ together.
Since $\theta\le1$, the sum is at most $C^mJ_m$ in this range.

We may therefore suppose that $m\le\ell/(2K)$.
We use the fixed spanning order $a_0,\ldots,a_\ell$ of $S$ to bound $h$ from below in terms of the number of vertices deleted early in this order.
Let $b$ be the number of deleted vertices among $a_0,\ldots,a_{\ell-Km}$.
Since $\ell-Km+1>m$, we may choose a vertex of $B$ in this initial segment.
We claim that for every $1\le i\le\ell-Km$, both coordinates in $P_i$ belong to $D(B)$. Otherwise, all vertices of $B$ would agree on some value $x$ in one of these coordinates. By Lemma \ref{lem:tail}, more than $(\ell-i)/K\ge m$ later vertices differ from $x$ in this coordinate. All of them would have to be deleted, whereas we have deleted only $m$ vertices.

Of the last $Km$ vertices, exactly $Km-m+b$ belong to $B$.
Each of these vertices differs from the chosen vertex in the initial segment in both coordinates of its own pair.
Hence the corresponding pairs also lie in $D(B)$. Since these pairs and $P_1,\ldots,P_{\ell-Km}$ are pairwise disjoint, we obtain
\[
|D(B)|\ge 2(\ell-Km)+2(Km-m+b)=2(\ell-m+b)
\quad \text{and} \quad h\ge2b.
\]

For fixed $b$, we may choose the $b$ deleted vertices in the initial segment in at most $(\ell+1)^b$ ways and the deleted vertices among the last $Km$ vertices in at most $2^{Km}$ ways.
To combine this count with \eqref{eq:mark}, we note that the assumptions on $\ell$ imply $(\ell+1)\theta=2\ell^2/d+2\ell/d\le9$.
If $b=0$, the factor following $4^mJ_m$ in \eqref{eq:mark} is at most $9$, since either $h=0$ or $\theta^h\le\theta$.
If $b\ge1$, then $h\ge2b\ge b+1$, and hence
\[
(\ell+1)^b(\ell+1)\theta^h\le ((\ell+1)\theta)^{2b}\le9^{2b}.
\]
Summing first over the choices of the deleted vertices and then over $b$, we see that the sum of \eqref{eq:mark} over all $B$ is at most $4^mJ_m2^{Km}(9+\sum_{b=1}^m9^{2b})\le C^mJ_m$.
\end{proofcases}
Combining the two cases and recalling the definition of $J_m$, we obtain the desired bound by absorbing $(q-1)^{2m}$ into $C^m$.
\end{proof}

\subsection{The second moment}\label{subsec:h-upper}

We now take $\ell=\lceil s\rceil+u$, where $s=\sqrt d$ and $u$ is a fixed nonnegative integer to be chosen later.
For sufficiently large $d$, we have $2\ell\le d$ and $\ell\le2\sqrt d$, as required in Lemma \ref{lem:pairs}.
Let $X$ denote the number of members of $\calG$ contained in $A$, and let $\mu=\E_p X$.
By Lemma \ref{lem:tail}, at least half of the $N_\ell$ sets that sequentially span any fixed projection of dimension $2\ell$ belong to $\calG$.
Since all these sets have the same size, it follows from Lemma \ref{lem:mean} that
\begin{equation}\label{eq:mean}
\mu\asymp_u d^{-2}y^s.
\end{equation}
We shall use Lemma \ref{lem:pairs} to obtain the following bound on the variance of $X$.

\begin{lemma}\label{lem:moments}
For every fixed nonnegative integer $u$ and every $p$ as in \eqref{eq:p}, we have $\Var_p X\le C_u\mu$ for sufficiently large $d$.
\end{lemma}

\begin{proof}
For each $S\in\calG$, we consider the indicator of the event $S\subseteq A$. The variance of each indicator is at most its expectation, so the sum of the variances is at most $\mu$. Since the indicators corresponding to disjoint sets are independent, it remains to consider distinct $S,T\in\calG$ with $B=S\cap T\ne\varnothing$.
If $|T\setminus S|=m$, then $|B|=\ell+1-m$ and the covariance of the two indicators is at most $\Prob_p(S\cup T\subseteq A)=p^{\ell+1+m}$.

We sum the covariances over ordered pairs. For fixed $S$ and $B=S\cap T$, every possible $T$ belongs to $\mathcal C(B)$. Some members of this family may meet $S$ in a set strictly containing $B$. We therefore use $|\mathcal C(B)|$ only as an upper bound on the number of choices for $T$ whose intersection with the first set is exactly $B$.
By Lemma \ref{lem:pairs} and the identity $\mu=|\calG|p^{\ell+1}$, we obtain
\begin{align*}
\Var_p X
&\le\mu+\sum_{S\in\calG}p^{\ell+1}
\sum_{m=1}^{\ell}p^m
\sum_{\substack{B\subseteq S\\ |B|=\ell+1-m}}|\mathcal C(B)|\\
&\le\mu\left(1+\sum_{m=1}^{\ell}(Cd^2q^{2\ell}p)^m q^{-m(m+1)}\right).
\end{align*}
By \eqref{eq:p}, $d^2q^{2\ell}p=(q^4/\gamma)q^{2(\ell-s)}y=O_u(1)$.
The desired bound now follows from the ratio test, since the series $\sum_{m\ge1}b^m q^{-m(m+1)}$ converges for every fixed $b>0$.
\end{proof}

\subsection{Growth from an infected projection}\label{subsec:growth}

If $X>0$, then some projection of dimension $2\ell$ is internally spanned by $A$.
We next show that, for a suitable choice of $u$, the infection spreads from a fixed projection of this dimension to the whole graph with probability arbitrarily close to one.

\begin{lemma}\label{lem:grow}
For every $\varepsilon>0$, there is a nonnegative integer $u=u(q,\varepsilon)$ with the following property.
Let $\ell=\lceil s\rceil+u$ and let $F$ be any fixed projection of dimension $2\ell$.
For sufficiently large $d$ and every $p$ satisfying \eqref{eq:p}, we have
\[
\Prob_p([F\cup A]_2=[q]^d)\ge1-\varepsilon.
\]
\end{lemma}

\begin{proof}
Starting with all vertices of $F$ infected, we first show that the infection reaches a projection of dimension at least $d/2$ with probability at least $1-\varepsilon/2$.
As long as the current infected projection has dimension $k<d/2$, we look for a vertex of $A$ at distance two from it.
At the first step, we inspect all vertices at this distance.
At each subsequent step, we inspect only those vertices at distance two that differ from the previous fixed values in at least one of the two most recently freed coordinates.
If none of the inspected vertices belongs to $A$, we stop. Otherwise, we choose the first vertex of $A$ among the inspected vertices according to a fixed order. It follows from Lemma \ref{lem:merge} and \eqref{eq:dimension} that by adjoining this vertex we obtain an infected projection of dimension $k+2$.

We claim that no vertex is inspected twice.
Indeed, after the first step, each vertex we inspect differs from the preceding projection in at least three fixed coordinates. Two of them account for its distance from the current projection, and at least one belongs to the most recently freed pair. As the projections are nested, this vertex was at distance at least three from every earlier projection.
Moreover, the states already revealed determine which vertices we inspect next. Thus, conditional on these states, each newly inspected vertex belongs to $A$ independently with probability $p$.

We now estimate the probability that the procedure stops before reaching the required dimension. There are $\binom{d-k}{2}(q-1)^2q^k$ vertices at distance two from the current projection.
At each step after the first, we exclude exactly a fraction $q^{-2}$ of these vertices, since the excluded vertices have prescribed entries in two free coordinates.
For $k<d/2$, we have $\binom{d-k}{2}\ge d(d-2)/8$ and $(1-q^{-2})(q-1)^2\ge3/4$.
Hence we inspect at least $d^2q^k/16$ vertices at each step for sufficiently large $d$.
After $j$ successful steps we have $k=2\ell+2j$.
Since $\ell\ge s+u$ and $y\ge1$, it follows from \eqref{eq:p} that the conditional probability of failure at the next step, if $k<d/2$, is at most
\[
(1-p)^{d^2 q^k/16}\le\exp(-pd^2q^k/16)
\le\exp\left(-\frac{q^4}{16\gamma}q^{2(u+j)}\right).
\]
Summing the last expression over $j\ge0$, we obtain the tail of a convergent series. We choose $u$ sufficiently large that this tail is less than $\varepsilon/2$. By summing over the possible steps at which the first failure occurs, we see that the probability of stopping below dimension $d/2$ is at most $\varepsilon/2$.

It remains to show that, with probability tending to one, the infection spreads from any infected projection of dimension at least $d/2$ to the whole graph.
Since we may leave each coordinate free or fix it at one of $q$ values, there are $(q+1)^d$ projections in total.
By the union bound, the probability that some projection of dimension at least $d/2$ contains no vertex of $A$ is at most $(q+1)^d\exp(-p q^{d/2})=o(1)$. Here we have used the fact that $p q^{d/2}/d\to\infty$, which follows from \eqref{eq:p}.

To see why this suffices, we suppose that every projection of dimension at least $d/2$ meets $A$ and that one such projection is infected.
If this projection has a fixed coordinate, we change its value to obtain a parallel projection of the same dimension.
By assumption, the parallel projection contains a vertex of $A$. Since this vertex is at distance one from the infected projection, we may free the chosen coordinate by Lemma \ref{lem:merge}. Repeating this argument for the remaining fixed coordinates, we obtain the whole graph.
Thus the probability of failure is at most $\varepsilon/2+o(1)\le\varepsilon$ for sufficiently large $d$.
\end{proof}

Some care is needed in applying the preceding lemma. If we choose a set $S$ counted by $X$ after observing $A$, our choice may reveal information about the initial states outside $H(S)$. We therefore apply Lemma \ref{lem:grow} to each fixed $S\in\calG$ before summing over $S$.

\begin{lemma}\label{lem:upper}
For every $0<\varepsilon<1$, there is a constant $C_\varepsilon>0$ depending only on $q$ and $\varepsilon$ such that, for sufficiently large $d$ and every $p$ as in \eqref{eq:p},
\[
\Prob_p(\mathcal E)\ge
(1-\varepsilon)^2\frac{d^{-2}y^s}{d^{-2}y^s+C_\varepsilon}.
\]
\end{lemma}

\begin{proof}
We choose $u$ as in Lemma \ref{lem:grow} and fix $S\in\calG$.
If $S\subseteq A$, then $H(S)=[S]_2\subseteq[A]_2$, and consequently $[H(S)\cup A]_2=[A]_2$.
Hence, on this event, $A$ percolates if and only if $H(S)\cup A$ percolates. The latter event depends only on the initial states outside $H(S)$ and is therefore independent of $\{S\subseteq A\}$. By Lemma \ref{lem:grow}, we obtain
\[
\Prob_p(\mathcal E\mid S\subseteq A)
=\Prob_p\bigl([H(S)\cup A]_2=[q]^d\bigr)\ge1-\varepsilon.
\]
Multiplying by $\Prob_p(S\subseteq A)=p^{\ell+1}$ and summing over $S\in\calG$, we obtain
\[
\E_p[X\mathbf 1_{\mathcal E}]
=\sum_{S\in\calG}p^{\ell+1}\Prob_p(\mathcal E\mid S\subseteq A)
\ge (1-\varepsilon)\mu.
\]
Combining the Cauchy--Schwarz inequality with the variance bound in Lemma \ref{lem:moments}, we obtain
\[
\Prob_p(\mathcal E)\ge
\frac{(\E_p[X\mathbf 1_{\mathcal E}])^2}{\E_p[X^2]}
\ge\frac{(1-\varepsilon)^2\mu^2}{\mu^2+C_u\mu}
=(1-\varepsilon)^2\frac{\mu}{\mu+C_u}.
\]
By \eqref{eq:mean}, $\mu\ge c_u d^{-2}y^s$ for some $c_u>0$.
We may therefore take $C_\varepsilon=C_u/c_u$, since $u$ depends only on $q$ and $\varepsilon$.
\end{proof}

\begin{proof}[Proof of Theorem \ref{thm:hamming}]
We fix $0<\eta<1$ and choose $0<\varepsilon<1$ such that $(1-\varepsilon)^2>\eta$.
For a fixed $M>0$, let $y_\pm=\exp((2\ln d\pm M)/s)$.
Then $d^{-2}y_\pm^s=e^{\pm M}$ and $1\le y_-\le y_+\le2$ for sufficiently large $d$.
We may therefore apply Lemmas \ref{lem:lower} and \ref{lem:upper} to obtain
\[
\Prob_{p_*y_-}(\mathcal E)\le Ce^{-M}
\quad\text{and}\quad
\Prob_{p_*y_+}(\mathcal E)\ge (1-\varepsilon)^2\frac{e^M}{e^M+C_\varepsilon}.
\]
Here the constants $C$ and $C_\varepsilon$ are independent of $M$.
Since $(1-\varepsilon)^2>\eta$, we may choose $M$ depending only on $q$ and $\eta$ so that $Ce^{-M}<\eta$ and $(1-\varepsilon)^2e^M/(e^M+C_\varepsilon)>\eta$.
By the monotonicity of the percolation probability in $p$, it follows that
\[
p_*y_-\le p_\eta(K_q^{\square d},2)\le p_*y_+.
\]
By Taylor's formula, we have $y_\pm=1+(2\ln d\pm M)/\sqrt d+O_M((\ln d)^2/d)$. Since $(\ln d)^2/d=o(d^{-1/2})$, the result follows by substituting these estimates into the preceding inequalities and using \eqref{eq:p}.
\end{proof}

\section{The upper bound on the hypercube}\label{sec:upper}

We now turn to the proof of Theorem \ref{thm:cube}. Throughout this section and Section \ref{sec:closed}, we fix $r\ge2$ and let $t=d^{1/2^{r-1}}$.
Unless otherwise stated, all asymptotic estimates in these two sections are taken as $d\to\infty$ with $r$ fixed.

The main idea for the upper bound is to compare the probabilities of percolation at two consecutive thresholds. When we enlarge an infected face by freeing one coordinate, every vertex of the opposite face has an infected neighbour in the original face. Hence, to infect the enlarged face at threshold $r$, it suffices that the initial infections in the opposite face percolate there at threshold $r-1$.

\subsection{Percolation on opposite faces}\label{subsec:faces}

In an expression such as $\Prob_p([A]_\ell=V_i)$, we choose the initial set $A$ in $V_i$ and run the process on $[2]^i$.
Following Balogh, Bollob\'as, and Morris \cite{BBM}, we say that a face is internally spanned at threshold $\ell$ if the initial infections in it spread to the entire face using only its edges.
By Lemma \ref{lem:merge}, this agrees with the definition in Subsection \ref{subsec:counts} when $\ell=2$.
For a face of dimension $i$, the probability of internal spanning is $\Prob_p([A]_\ell=V_i)$.
In particular, $\Prob_p([A]_\ell=V_0)=p$.
By fixing a free coordinate of a face of dimension $i+1$ to $0$ or $1$, we obtain two opposite faces of dimension $i$.

\begin{lemma}\label{lem:face}
Let $\ell,m,n$ be integers with $\ell\ge 2$ and $0\le m<n$, and suppose that $0<p\le 1$.
For $\mu=2^{n-m}\Prob_p([A]_\ell=V_m)$, we have
\begin{align}
 \Prob_p([A]_\ell=V_n)&\ge p\prod_{i=0}^{n-1} \Prob_p([A]_{\ell-1}=V_i),\label{eq:one}\\
 \Prob_p([A]_\ell\ne V_n)&\le \mu^{-1}+2\sum_{i=m}^{n-1}\Prob_p([A]_{\ell-1}\ne V_i).\label{eq:many}
\end{align}
\end{lemma}

\begin{proof}
We first describe how to extend an infected face. Starting with a fixed face of dimension $m$, we free the remaining coordinates one at a time in a prescribed order. If the current face of dimension $i$ is infected, then each vertex of the opposite face of dimension $i$ has an infected neighbour in the current face. Thus, whenever the opposite face is internally spanned at threshold $\ell-1$, we may infect its vertices in the same order at threshold $\ell$ in the enlarged cube.
At each step, the opposite face is disjoint from the cube reached so far. It follows that the initial face and all the successive opposite faces are pairwise disjoint. Hence their internal spanning events are independent.
To prove \eqref{eq:one}, we start with a fixed vertex. The probability that this vertex is initially infected and that each successive opposite face is internally spanned at threshold $\ell-1$ is exactly the product on the right hand side of \eqref{eq:one}. As we have just seen, this event implies percolation.

To prove \eqref{eq:many}, we allow several possible starting faces. We partition $V_n$ into $2^{n-m}$ parallel faces of dimension $m$ by fixing the same $n-m$ coordinates in all possible ways.
Let $X$ denote the number of faces in this partition that are internally spanned at threshold $\ell$.
Since these faces are disjoint, $X$ has a binomial distribution with mean $\mu$ and variance at most $\mu$. In particular, $\E_p X^2\le\mu^2+\mu$.
Among the faces counted by $X$, let $Z$ denote the number for which every successive opposite face is internally spanned at threshold $\ell-1$.
For each fixed starting face, the events in question are independent by the preceding argument. Thus, by linearity of expectation, we have $\E_p Z=\mu b$, where $b=\prod_{i=m}^{n-1}\Prob_p([A]_{\ell-1}=V_i)$.
The opposite faces arising from different starting faces may overlap. However, since $0\le Z\le X$, we still have $\E_p Z^2\le\mu^2+\mu$.
As $Z>0$ implies percolation, we may apply the Cauchy--Schwarz inequality to $\E_p[Z\mathbf 1_{\{Z>0\}}]=\E_p Z$ to obtain
\[
 \Prob_p([A]_\ell=V_n)\ge\Prob_p(Z>0)\ge\frac{(\E_p Z)^2}{\E_p Z^2}
 \ge\frac{\mu b^2}{1+\mu}.
\]
Taking complements, we use $1-\mu b^2/(1+\mu)\le\mu^{-1}+1-b^2$. Since the union bound yields $1-b^2\le2(1-b)\le2\sum_{i=m}^{n-1}\Prob_p([A]_{\ell-1}\ne V_i)$, we obtain \eqref{eq:many}.
\end{proof}

\subsection{Induction on the threshold}\label{subsec:induction}

We first apply \eqref{eq:one} to obtain a lower bound on the probability of percolation in every dimension. We then use this bound to estimate $\mu$ in \eqref{eq:many} and hence to bound the probability of failure in large dimensions.

\begin{lemma}\label{lem:spanning}
For integers $\ell\ge1$, let $a_\ell=4^{-\ell}$, $D_1=4$ and $D_\ell=32D_{\ell-1}^2$ for $\ell\ge2$.
For $\ell\ge1$ and $0<p\le1$, let $u=1+\ln(1/p)$. Then
\begin{align}
 -\ln\Prob_p([A]_\ell=V_n)&\le D_\ell u^{2^{\ell-1}} &&\text{for }n\ge 0,\label{eq:spanning}\\
 \Prob_p([A]_\ell\ne V_n)&\le e^{-a_\ell n} &&\text{for }n\ge D_\ell u^{2^{\ell-1}}.\label{eq:tail}
\end{align}
\end{lemma}

\begin{proof}
We proceed by induction on $\ell$.
When $\ell=1$, every nonempty set percolates. Hence $\Prob_p([A]_1=V_n)=1-(1-p)^{2^n}\ge p$, which proves \eqref{eq:spanning} with $D_1=4$.
If $n\ge 4u$, then $\ln(1/p)\le n/4\le n(\ln 2)/2$ and $p2^n\ge 2^{n/2}\ge n$ for $n\ge 4$.
It follows that $\Prob_p([A]_1\ne V_n)\le e^{-p2^n}\le e^{-n}$. This proves \eqref{eq:tail} since $a_1=1/4$.

We now suppose that $\ell\ge 2$ and that both estimates hold for $\ell-1$.
Let $\tau=2^{\ell-2}$, $a=a_{\ell-1}$ and $D=D_{\ell-1}$.
By the recurrence for $D_\ell$, we have $D\ge4^{\ell-1}=1/a$.
To estimate the product in \eqref{eq:one}, we apply the two parts of the induction hypothesis to different ranges of the index. Let $i_0=\lceil Du^\tau\rceil$.
If $0\le i<i_0$, then by \eqref{eq:spanning} we have $-\ln\Prob_p([A]_{\ell-1}=V_i)\le Du^\tau$.
On the other hand, if $i\ge i_0$, then \eqref{eq:tail} implies that $\Prob_p([A]_{\ell-1}\ne V_i)\le e^{-ai}\le 1/2$.
For $n\ge1$, we take logarithms in \eqref{eq:one} and use the inequality $-\ln(1-x)\le2x$ for $0\le x\le1/2$. The terms with $i<i_0$ contribute at most $i_0Du^\tau$, even if $n<i_0$. Combining the two estimates, we obtain
\[
 -\ln\Prob_p([A]_\ell=V_n)\le u+i_0Du^\tau+2\sum_{i=i_0}^{\infty}e^{-ai}
 \le B_\ell u^{2\tau},
\]
where $B_\ell=1+D(D+1)+2/(1-e^{-a})$, since $i_0\le (D+1)u^\tau$ and $u\ge 1$.
When $n=0$, the same bound follows from $\Prob_p([A]_\ell=V_0)=p$.

Since $1-e^{-a}\ge a/2$ and $D\ge4$, we have $B_\ell\le 1+D(D+1)+4D\le4D^2$.
Consequently, $D_\ell=32D^2\ge\max\{2(D+1),4B_\ell/\ln 2\}$. In particular, since $2\tau=2^{\ell-1}$, we obtain \eqref{eq:spanning}.
To prove \eqref{eq:tail}, we suppose that $n\ge D_\ell u^{2\tau}$ and take $m=\lfloor n/2\rfloor$. Since $u\ge1$, we have $m\ge n/2-1\ge Du^\tau$.
Applying the bound just proved with constant $B_\ell$ in dimension $m$, we obtain from the definition of $\mu$ in Lemma \ref{lem:face} that
\[
 \ln\mu=(n-m)\ln 2+\ln\Prob_p([A]_\ell=V_m)
 \ge (n/2)\ln 2-B_\ell u^{2\tau}\ge (n/4)\ln 2.
\]
Since $m\ge Du^\tau$, we may apply the induction hypothesis for each $i\ge m$ to bound the probability of failure at threshold $\ell-1$ by $e^{-ai}$. Substituting these estimates into \eqref{eq:many}, summing the geometric series and using $m\ge n/2-1$, we obtain
\[
 \Prob_p([A]_\ell\ne V_n)\le e^{-n(\ln 2)/4}+\frac{2e^a}{1-e^{-a}}e^{-an/2}.
\]
Since $a_\ell=a/4\le(\ln 2)/8$ and $a_\ell D_\ell=8aD^2\ge8D$, we have
\[
 1+\frac{2e^a}{1-e^{-a}}\le 1+4eD\le e^{8D}\le e^{a_\ell D_\ell}.
\]
Combining the last two inequalities, we see that the probability of failure is at most $e^{a_\ell D_\ell-2a_\ell n}\le e^{-a_\ell n}$. This proves \eqref{eq:tail} and completes the induction.
\end{proof}

To obtain the stronger estimate in Theorem \ref{thm:cube}, we shall show that if percolation fails, then many disjoint faces fail to be internally spanned. For this purpose, we need the following result.

\begin{lemma}[Simon {\cite{Simon}}]\label{lem:simon}
Let $0\le k\le n$ be integers.
Every nonempty subgraph of $[2]^n$ with minimum degree at least $k$ has at least $2^k$ vertices.
\end{lemma}

\begin{proof}[Proof of the upper bound in Theorem \ref{thm:cube}]
It follows from the recurrence in Lemma \ref{lem:spanning} that $D_r=128^{2^{r-1}}/32$.
We take $c_r=1/256$, $p=e^{-c_rt}$ and $m=\lfloor d/2\rfloor$.
For $t\ge256$, we have $1+c_rt\le t/128$ and hence $D_r(1+c_rt)^{2^{r-1}}\le d/32\le m$.
We partition $V_d$ into $J=2^{d-m}$ parallel faces of dimension $m$.
By Lemma \ref{lem:spanning}, the probability that a given face fails to be internally spanned at threshold $r$ is at most $e^{-a_rm}$. Moreover, these events are independent, since the faces are disjoint.

We now suppose that percolation fails. Each vertex of the nonempty set $V_d\setminus[A]_r$ has at most $r-1$ neighbours in $[A]_r$. Hence this set induces a graph of minimum degree at least $d-r+1$.
It follows from Lemma \ref{lem:simon} that at least $2^{d-r+1}$ vertices remain healthy.
None of these vertices belongs to an internally spanned face. Since each face contains only $2^m$ vertices, at least $J/2^{r-1}$ faces fail to be internally spanned.
By independence, the probability that all the faces in a given collection of at least $J/2^{r-1}$ faces fail to be internally spanned is at most $e^{-a_rmJ/2^{r-1}}$. Taking the union bound over at most $2^{J}$ collections, we obtain
\[
 \Prob_p([A]_r\ne V_d)\le 2^{J} e^{-a_rmJ/2^{r-1}}
 =\exp\left[-J\left(\frac{a_rm}{2^{r-1}}-\ln 2\right)\right]\le \exp(-2^{d/2}),
\]
where the last inequality follows from $J\ge 2^{d/2}$ and $a_rm/2^{r-1}-\ln 2\ge 1$ for sufficiently large $d$.
For sufficiently large $d$, this probability is less than $1/2$. It follows that $p_c([2]^d,r)\le e^{-c_rt}$.
\end{proof}

\section{The lower bound on the hypercube}\label{sec:closed}

To prove the lower bound on $p_c([2]^d,r)$, we shall cover small sets of initially infected vertices by closed sets of controlled size. We recall that $H\subseteq V_d$ is closed at threshold $\ell$ if every vertex outside $H$ has fewer than $\ell$ neighbours in $H$. If $A\subseteq H$ and $H$ is closed at threshold $\ell$, then $[A]_\ell\subseteq H$. Indeed, the first vertex to be infected outside $H$ would require at least $\ell$ neighbours in $H$.

For $1\le i\le r$, let $b_i=t^{2^{i-1}}$ and $n_i=b_i/t$.
Thus $n_1=1$, $tn_r=d$ and $b_{i+1}=b_i^2$ for $i<r$.
We use the numbers $n_i$ as upper or lower bounds on the sizes of sets, so they need not be integers.
Since $\sum_{i=1}^j 2^{i-1}=2^j-1$, we have $n_{j+1}=\prod_{i=1}^j b_i$ for $1\le j<r$. With this notation, we can state the main lemma of this section.

\begin{lemma}\label{lem:closed}
For fixed $r\ge2$, there is a constant $K>0$ such that the following holds for sufficiently large $d$.
Let $1\le j<r$ and let $W\subseteq V_d$ satisfy $|W|<n_{j+1}$. Then there exist sets
\[
 \varnothing=H_0\subseteq H_1\subseteq\cdots\subseteq H_j\subseteq V_d
 \quad \text{and} \quad W\subseteq H_j
\]
such that $H_m$ is closed at threshold $m+1$ for $1\le m\le j$ and
\begin{equation}\label{eq:diff}
 |H_j\setminus H_{j-h}|\le \exp(Kb_h)\quad (1\le h\le j).
\end{equation}
\end{lemma}

The important feature of \eqref{eq:diff} is that for fixed $h$ the bound is independent of $j$.
For example, if $r\ge3$ and $j=2$, then $|H_2|\le\exp(Kt^2)$, whereas $|H_2\setminus H_1|\le\exp(Kt)$.
We shall use the smaller of these two bounds in Subsection \ref{sec:lower} when merging parts of sizes $a$ and $b$ with $a<t\le b<t^3$.

\subsection{A dimension estimate}\label{subsec:dimension}

The first step in the proof of Lemma \ref{lem:closed} is to estimate the increase in the dimension of a space of functions when we adjoin the products of its elements with the coordinate functions.

In this subsection and the next, we regard the coordinates of each $x\in V_d$ as real numbers.
For $X\subseteq V_d$, let $\R^X$ be the space of real functions on $X$.
For a subspace $U\le\R^X$, we define
\[
 \supp U=\{x\in X:\exists f\in U,\ f(x)\ne 0\}
 \quad \text{and} \quad \M U=U+\sum_{i=1}^d x_i U,
\]
where $x_iU$ consists of the functions $x\mapsto x_i f(x)$ with $f\in U$. Thus $\supp U$ is the union of the supports of the functions in $U$.
For $Y\subseteq X$, let $U|_Y=\{f|_Y:f\in U\}$.
Since restriction commutes with multiplication by a coordinate, we have $(\M U)|_Y=\M(U|_Y)$.

\begin{lemma}\label{lem:rank}
Let $a>0$, let $h$ be a nonnegative integer and let $d\ge1$ be an integer. Suppose that $s\ge2$ and
\begin{equation}\label{eq:rank-range}
 2^{h+3}(h+1)\ln(2s)\bigl(\sqrt s+\ln(2d)\bigr)\le as.
\end{equation}
Let $X\subseteq V_d$ and $U\le\R^X$ with $\dim U\le s^{h/2}$.
If $|\supp B|\ge e^{as}\dim B$ for every $B\le U$, then $\dim\M U\ge cs\dim U$, where $c=a/4^{h+3}$.
\end{lemma}

\begin{proof}
We prove the lemma by induction on $h$. The conclusion is immediate when $U=\{0\}$, so we may assume that $U\ne\{0\}$.
We first suppose that $h=0$. By the dimension bound, $U$ is spanned by a single nonzero function $f$.
Every function in $\M U$ vanishes outside $\supp U$. On $\supp U$, we may divide the generators $f,x_1f,\ldots,x_df$ by $f$ to obtain $1,x_1,\ldots,x_d$. It follows that $\dim\M U$ is the rank of the matrix whose columns are $(1,x)$ for $x\in\supp U$.
Subtracting a fixed column from all the others, we see that this rank is $b+1$, where $b$ is the affine dimension of $\supp U$.
We recall that every affine subspace of dimension $b$ in $\R^d$ admits an injective projection onto $b$ coordinates. Indeed, we may choose a matrix whose columns form a basis of its direction space. The matrix has $b$ linearly independent rows, and the corresponding coordinates have the required property.
As each coordinate takes only the values zero and one on $X$, it follows from the support condition that $e^{as}\le|\supp U|\le 2^b$.
Thus $\dim\M U=b+1\ge as/\ln 2$, as required for $h=0$.

We now suppose that $h\ge1$. We observe that \eqref{eq:rank-range} still holds with $(a/2,h-1)$ in place of $(a,h)$, since the left hand side decreases by at least half. The corresponding constant is $c_0=(a/2)/4^{h+2}=2c$.
Suppose, to the contrary, that $\dim\M U<cs\dim U$.
We shall repeatedly choose a nonzero subspace and restrict its domain. At each step the ratio of dimensions does not increase, and either this ratio or the dimension of the space decreases. We first bound the number of such steps and then show that we can always perform one more step.
For convenience, we continue to denote the current space by $U$. At the beginning of each step, we have $0<\dim U\le s^{h/2}$, $\dim\M U/\dim U<cs$ and $|\supp B|\ge M\dim B$ for every $B\le U$.
Initially $M=e^{as}$, and we perform a step whenever $M\ge e^{as/2}$.

At each step, we choose a nonzero subspace $V\le U$ minimising $\rho=\dim\M V/\dim V$.
We can make such a choice since both dimensions take only finitely many integer values.
We restrict the domain to $\supp V$, which we denote by $X$ for this step. Since every function in $\M V$ vanishes outside $X$, this restriction preserves the dimensions and supports of all subspaces of $V$ and their images under $\M$.
Let $n=\dim V$ and $k=\dim\M V$.
By the support condition and the choice of $V$, we have $|X|\ge Mn$, $k=\rho n$, and $\dim\M B\ge\rho\dim B$ for every $B\le V$.

We claim that some coordinate $i$ splits $X$ into two classes of size at least $|X|/(4d)$ each.
Otherwise, the union of the smaller classes over all $d$ coordinates would have size less than $|X|/4$. All coordinates would be fixed outside this union, so its complement would contain at most one point. On the other hand, the complement contains more than $3|X|/4$ points, a contradiction since $|X|\ge e^{as/2}>2$ by \eqref{eq:rank-range}.
We fix such a coordinate. Since a function is determined by its restrictions to the two classes, the dimensions of the two restrictions of $V$ sum to at least $n$.
If the restriction to one class has dimension less than $n/2$, we take this class as $Y$ and let $M'=M/(8d)$.
Otherwise, we choose a larger class as $Y$, breaking ties arbitrarily, and let $M'=M/4$.
In the first case, we have $|Y|\ge Mn/(4d)$, while in the second case we have $|Y|\ge Mn/2$. Thus, by our choice of the class, in either case
\[
 |Y|>M'n\quad \text{and} \quad \dim(V|_{X\setminus Y})\ge n/2.
\]

We next show that by passing to a subset of $Y$ we can retain the support condition with $M'$ in place of $M$.

\begin{claim}\label{cl:restrict}
There is a subset $Y'\subseteq Y$ such that $V|_{Y'}\ne\{0\}$ and $|\supp T|\ge M'\dim T$ for every $T\le V|_{Y'}$.
\end{claim}

\begin{claimproof}
Among the subspaces $B\le V$ with $|\supp B\cap Y|\le M'\dim B$, we choose one of maximum dimension $b$.
This is possible since the zero space satisfies the inequality. Moreover, as $Y\subseteq\supp V$ and $|Y|>M'n$, we have $b<n$.
Let $Y'=Y\setminus\supp B$.
We consider the restriction of the functions in $V$ to $Y'$. The kernel of this map contains $B$, and the support of the kernel meets $Y$ only in $\supp B\cap Y$. Thus the kernel satisfies the same inequality as $B$. By the maximality of $b$, the kernel is precisely $B$. In particular, $\dim(V|_{Y'})=n-b>0$.
For any $T\le V|_{Y'}$, the inverse image of $T$ under restriction has dimension $b+\dim T$. Its support in $Y$ is contained in $(\supp B\cap Y)\cup\supp T$ and hence has size at most $M'b+|\supp T|$.
If $|\supp T|<M'\dim T$, then $T\ne\{0\}$. Its inverse image would therefore have dimension greater than $b$ and would satisfy the inequality used to choose $B$, contrary to the maximality of $b$.
\end{claimproof}

With $B$ and $Y'$ as in the proof of the claim, we now compare the ratios of dimensions before and after restriction.

Let $L$ be the dimension of the kernel of the restriction map $\M V\to(\M V)|_{Y'}$.
Since the functions in $B$ vanish on $Y'$, this kernel contains $\M B$. It also contains $\{\mathbf 1_{X\setminus Y}f:f\in V\}$, as the indicator of the discarded class on $X$ is either $x_i$ or $1-x_i$. The latter space has dimension $\dim(V|_{X\setminus Y})$.
Recalling that $\dim\M B\ge\rho b$ and that restriction commutes with $\M$, we obtain
\[
 L\ge\max\{\dim\M B,n/2\}\ge\max\{\rho b,n/2\}
 \quad \text{and} \quad
 \frac{\dim\M(V|_{Y'})}{\dim(V|_{Y'})}=\frac{k-L}{n-b}\le\rho.
\]
Thus the ratio does not increase. We now distinguish two cases according to the dimension lost under restriction.

\begin{proofcases}
\proofcase{$b<n/\sqrt s$.}\label{case:rank-small}Since $n\le s^{h/2}$, we have $b\le s^{(h-1)/2}$.
Before restriction to $Y'$, every subspace of $B$ satisfies the support condition with $M\ge e^{as/2}$.
We may therefore apply the induction hypothesis with $a/2,h-1$ to obtain $\dim\M B\ge c_0sb\ge2\rho b$, where the last inequality follows from $\rho<cs$ and $2c\le c_0$. The same estimate holds when $b=0$.
Taking the average of the two lower bounds $2\rho b$ and $n/2$ for $L$, we obtain $L\ge\rho b+n/4$.
Substituting this bound for $L$, we see that the new ratio is at most $\rho-n/(4(n-b))\le\rho-1/4$.

\proofcase{$b\ge n/\sqrt s$.}\label{case:rank-large}In this case, we have $\dim(V|_{Y'})=n-b\le(1-1/\sqrt s)n$, while the ratio is at most $\rho$.
\end{proofcases}

We now replace $U$ by $V|_{Y'}$ and $M$ by $M'$. By Claim \ref{cl:restrict}, the required support condition is preserved. Choosing a minimising subspace at the next step cannot increase either the dimension or the ratio.
We next bound the number of times each case can occur. The ratio is initially less than $cs$, remains positive and decreases by at least $1/4$ in \mbox{Case \ref{case:rank-small}}. Hence this case occurs fewer than $4cs$ times.
If \mbox{Case \ref{case:rank-large}} occurs $v$ times, then $1\le s^{h/2}(1-1/\sqrt s)^v\le s^{h/2}e^{-v/\sqrt s}$.
It follows that $v\le(h/2)\sqrt s\ln s$.
We also need to count the steps at which $M'=M/(8d)$. At each such step, $\dim(V|_{Y'})\le\dim(V|_Y)<n/2$. Since the dimension then decreases by a factor of at least two, there are at most $(h/2)\log s$ such steps.
Each step decreases $\ln M$ by $\ln 4$, with an additional decrease of $\ln(2d)$ when $M'=M/(8d)$.
Combining these estimates, we see that the total decrease in $\ln M$ is at most
\[
 \left(4cs+\frac h2\sqrt s\ln s\right)\ln 4
 +\frac h2(\log s)\ln(2d)<\frac{as}{2}.
\]
Indeed, we have $4c\ln4\le a/8$, and by \eqref{eq:rank-range} the remaining terms sum to at most $h\ln(2s)(\sqrt s+\ln(2d))\le as/8$.
As the initial value of $M$ was $e^{as}$, it follows that $M$ always exceeds $e^{as/2}$. We can therefore perform another step, contradicting the bound on the total number of steps. This completes the induction.
\end{proof}

In the next subsection, we use the following consequence of Lemma \ref{lem:rank} for a family of vectors.
For a vector $u$, we represent $u\otimes(1,x)$ by the blocks $(u,x_1u,\ldots,x_du)$.

\begin{corollary}\label{cor:rank}
Let $D>0$ be fixed and let $h=\lceil2D\rceil$ and $\gamma=1/(2\cdot4^{h+3})$. Suppose that $s$ is sufficiently large.
Let $1\le d\le s^D$ and $X\subseteq V_d$ with $|X|>e^s$.
For each $x\in X$, let $u_x$ be a nonzero vector in a common real vector space of dimension at most $s^D$.
There is a nonempty $Y\subseteq X$ such that
\[
 \dim\spn\{u_x\otimes(1,x):x\in Y\}\ge
 \gamma s\dim\spn\{u_x:x\in Y\}.
\]
\end{corollary}

\begin{proof}
We use only the conditions $s\ge2$, $D\ln s<s/2$ and \eqref{eq:rank-range} with $a=1/2$. All three hold for sufficiently large $s$ since $d\le s^D$ and $D$ is fixed.
We also need the observation that the conclusion remains valid when $D$ varies with $s$, provided that these three conditions hold with $h=\lceil 2D\rceil$.
We choose a basis of the common vector space and let $U$ be the row space of the matrix with columns $u_x$, indexed by $x\in X$.
To obtain the support condition, we proceed as follows. Whenever the current space contains a subspace $B$ with $|\supp B|<e^{s/2}\dim B$, we delete $\supp B$ from the domain and restrict all functions to the remaining points.
Each restriction reduces the dimension by at least $\dim B$, since its kernel contains $B$.
The sum of the decreases in dimension is at most the initial dimension $\dim U$. Hence the procedure terminates after we have deleted at most $e^{s/2}\dim U\le e^{s/2}s^D<e^s$ points.
It follows that the remaining domain $Y$ is nonempty. Moreover, since every column is nonzero, $U|_Y\ne\{0\}$.
By the stopping rule, every subspace of $U|_Y$ satisfies the support condition of Lemma \ref{lem:rank} with $a=1/2$. As $\dim(U|_Y)\le s^D\le s^{h/2}$, we may apply the lemma to obtain $\dim\M(U|_Y)\ge\gamma s\dim(U|_Y)$.
The rows of the matrix with columns $u_x\otimes(1,x)$ for $x\in Y$ span $\M(U|_Y)$.
Applying the equality of row rank and column rank to both matrices, we obtain the desired inequality.
\end{proof}

\subsection{Construction of nested closed sets}\label{subsec:construction}

We are now ready to prove Lemma \ref{lem:closed}. Following the polynomial method of Hambardzumyan, Hatami, and Qian \cite{HHQ}, we assign distinct real numbers to the edge directions. We shall use interpolation to establish the closure property and Corollary \ref{cor:rank} to compare the dimensions at consecutive indices.

\begin{proof}[Proof of Lemma \ref{lem:closed}]
We take $E=\R^{d+1}$ and choose distinct real numbers $\alpha_1,\ldots,\alpha_d$.
For $x\in V_d$ and $z\in\R$, we define
\[
 v_x(z)=(1,(z-\alpha_1)x_1,\ldots,(z-\alpha_d)x_d)
 \quad \text{and} \quad w_m(x,z)=v_x(z)^{\otimes m}\quad (1\le m\le j).
\]
The coordinates of $w_m(x,z)$ in $E^{\otimes m}$ are all ordered products of $m$ coordinates of $v_x(z)$, with repetitions allowed.
In particular, each coordinate is a polynomial in $z$ of degree at most $m$.
It is obvious that if $x$ and $y$ differ only in coordinate $i$, then $v_x(\alpha_i)=v_y(\alpha_i)$ and hence $w_m(x,\alpha_i)=w_m(y,\alpha_i)$.

We shall repeatedly use the following elementary consequence of interpolation.
If a vector polynomial of degree at most $m$ belongs to a fixed subspace at $m+1$ distinct arguments, then all its values belong to that subspace.
Indeed, the Lagrange interpolation formula expresses each value as a linear combination of those $m+1$ values with the same coefficients in every coordinate.

For $1\le m\le j$, we construct subspaces $T_m\le E^{\otimes m}$ by successively adding vectors.
Initially, we take $T_m=\{0\}$ for $1\le m<j$ and $T_j=\spn\{w_j(x,z):x\in W,\ z\in\R\}$.
For each fixed $x$, interpolation at $j+1$ distinct points expresses every $w_j(x,z)$ as a linear combination of the corresponding $j+1$ values. It follows that $\dim T_j\le(j+1)|W|$.
At each step we define $L_1=T_1$ and $L_m=T_m+(L_{m-1}\otimes E)$ for $2\le m\le j$. For $1\le m\le j$, let
\[
 H_m=\{x\in V_d:w_m(x,z)\in L_m\text{ for every }z\in\R\}.
\]
We take $H_0=\varnothing$.
By our choice of $T_j$, we get $W\subseteq H_j$. Moreover, the sets are nested, since $w_m(x,z)=w_{m-1}(x,z)\otimes v_x(z)$ for $m\ge 2$.
To verify the closure property, we suppose that $x$ has at least $m+1$ neighbours in $H_m$ and choose $m+1$ of them. These neighbours differ from $x$ in $m+1$ distinct directions. Thus, for the corresponding $m+1$ values $\alpha_i$, the vector $w_m(x,\alpha_i)$ belongs to $L_m$. By interpolation, $w_m(x,z)\in L_m$ for all $z$, and hence $x\in H_m$. This proves the closure property at every stage.

It remains to ensure that \eqref{eq:diff} holds. Whenever $|H_m\setminus H_{m-1}|>\exp(b_{j+1-m})$ for some $2\le m\le j$, we proceed as follows. We fix such an $m$ and let $X=H_m\setminus H_{m-1}$ and $s=b_{j+1-m}$.
Let $\pi$ be the quotient map from $E^{\otimes(m-1)}$ onto $E^{\otimes(m-1)}/L_{m-1}$.
For each $x\in X$, we have $x\notin H_{m-1}$. By the definition of $H_{m-1}$, the vector polynomial $\pi w_{m-1}(x,z)$ is therefore not identically zero.
Thus, in any basis of the quotient, at least one coordinate is a nonzero polynomial. It follows that the vector vanishes for only finitely many values of $z$.
As $X$ is finite, we may choose a single $z$ distinct from all $\alpha_i$ such that $u_x=\pi w_{m-1}(x,z)\ne 0$ for every $x\in X$.

The map $\pi\otimes I_E$, where $I_E$ is the identity on $E$, has kernel $L_{m-1}\otimes E$. To see this, we extend a basis of $L_{m-1}$ to a basis of $E^{\otimes(m-1)}$.
Since $w_m(x,z)\in L_m$ and $L_m=T_m+(L_{m-1}\otimes E)$, we obtain
\[
 u_x\otimes v_x(z)=(\pi\otimes I_E)w_m(x,z)\in(\pi\otimes I_E)T_m
 \quad (x\in X).
\]
We now verify the hypotheses of Corollary \ref{cor:rank} with $D=r2^r$. Since $s\ge t$, $d=t^{2^{r-1}}$ and $d+1\le d^2$, both $d$ and the dimension of the quotient, which is at most $(d+1)^{m-1}$, are bounded by $s^D$.
Moreover, since $z\ne\alpha_i$ for every $i$, the diagonal map on $E$ taking $(1,x)$ to $v_x(z)$ is invertible. Applying this map to the last factor therefore preserves the dimension of any span of tensors.
It follows from Corollary \ref{cor:rank} that there is a nonempty $Y\subseteq X$ such that
\begin{equation}\label{eq:loss}
 \dim\spn\{u_x\otimes v_x(z):x\in Y\}\ge\gamma s\nu,
\end{equation}
where $\nu=\dim\spn\{u_x:x\in Y\}\ge1$ and $\gamma$ depends only on $r$.

To enlarge $T_{m-1}$, we choose $\nu$ vertices of $Y$ whose vectors $u_x$ form a basis of $\spn\{u_x:x\in Y\}$.
We adjoin the corresponding vectors $w_{m-1}(x,z)$ to the generators of $T_{m-1}$ and leave the other $T_i$ unchanged.
Since the new vectors are linearly independent modulo the old $L_{m-1}$, which contains $T_{m-1}$, we see that $\dim T_{m-1}$ increases by exactly $\nu$.
We then recompute all $L_i$ and $H_i$ from their definitions. None of these spaces or sets can shrink.
For each $x\in Y$, the image of $w_{m-1}(x,z)$ in the old quotient is a linear combination of the selected basis vectors. Thus $w_{m-1}(x,z)$ belongs to the new $L_{m-1}$ at the chosen value of $z$. We shall use this conclusion only at this value of $z$, so we do not require $Y\subseteq H_{m-1}$ after the step.
We repeat this operation as long as such an index $m$ exists. At each step the sum of the dimensions of the $T_i$ increases. Since this sum is bounded above by $\sum_{i=1}^j(d+1)^i$, the procedure terminates.

To estimate the final dimensions, we fix $2\le m\le j$ and consider the quotient dimension
\[
 R_m=\dim\bigl(L_m/(L_{m-1}\otimes E)\bigr).
\]
Since $L_m=T_m+(L_{m-1}\otimes E)$, we have $R_m=\dim T_m-\dim(T_m\cap(L_{m-1}\otimes E))$.

\begin{claim}\label{cl:quotient}
At each step with index $m$, the decrease in $R_m$ is at least $\gamma b_{j+1-m}$ times the increase in $\dim T_{m-1}$.
\end{claim}

\begin{claimproof}
At a step with this index, $T_m$ remains unchanged and $L_{m-1}$ grows.
We identify the quotient with $T_m/(T_m\cap(L_{m-1}\otimes E))$. As the denominator can only grow, the map sending each old coset to its new coset is a surjection.
For each $x\in Y$, we choose $t_x\in T_m$ such that $w_m(x,z)-t_x$ lies in the old $L_{m-1}\otimes E$. This is possible by the definition of $L_m$. Under the isomorphism from the old quotient to $(\pi\otimes I_E)T_m$, the coset of $t_x$ maps to $u_x\otimes v_x(z)$.
After the step, $w_{m-1}(x,z)$ belongs to the new $L_{m-1}$, and hence $w_m(x,z)$ belongs to the new $L_{m-1}\otimes E$. Since this space also contains $w_m(x,z)-t_x$, it contains $t_x$. It follows that the old coset of $t_x$ lies in the kernel of the surjection.
By \eqref{eq:loss}, the dimension of the kernel is at least $\gamma b_{j+1-m}\nu$. As $\dim T_{m-1}$ increased by $\nu$, the claim follows.
\end{claimproof}

At any other step, the increase in $R_m$ is at most the increase in $\dim T_m$, since $T_m\cap(L_{m-1}\otimes E)$ cannot shrink.
Since $R_m\ge0$, the total decrease is at most the initial value plus the total increase. Hence it is at most the final dimension of $T_m$.
On the other hand, the space $T_{m-1}$ is initially zero and is enlarged only at steps with index $m$. Summing the inequality in Claim \ref{cl:quotient} over these steps, we obtain for the final spaces
\[
 \gamma b_{j+1-m}\dim T_{m-1}\le\dim T_m\quad (2\le m\le j).
\]
We now iterate these inequalities, using $\prod_{i=1}^j b_i=n_{j+1}$ and the initial bound on $\dim T_j$, which remains unchanged. We obtain
\[
 \dim T_1\le\frac{(j+1)|W|}{\gamma^{j-1}\prod_{i=1}^{j-1}b_i}
 \le (j+1)\gamma^{1-j} b_j.
\]
When $j=1$, the product is empty and the same estimate follows directly from the initial choice of $T_1$.

To bound $|H_1|$, we fix $z$ outside $\{\alpha_1,\ldots,\alpha_d\}$.
For $x\in H_1$, the vector $(1,x)$ belongs to the inverse image of $T_1$ under the invertible diagonal map above.
As in the proof of Lemma \ref{lem:rank}, we can choose $\dim T_1$ coordinates so that projection onto these coordinates is injective on this space. Since every entry of $(1,x)$ is zero or one, we obtain $|H_1|\le 2^{\dim T_1}$.
For the remaining differences, it follows from the stopping rule that $|H_m\setminus H_{m-1}|\le\exp(b_{j+1-m})$ for $2\le m\le j$.
We now use the disjoint union $H_j\setminus H_{j-h}=\bigcup_{m=j-h+1}^j(H_m\setminus H_{m-1})$. Since $j+1-m\le h$, each term with $m\ge2$ has size at most $\exp(b_h)$. The term $H_1$ occurs only when $h=j$ and has size at most $2^{(j+1)\gamma^{1-j}b_h}$.
There are at most $r-1$ terms. Since $\gamma\le1$ and $b_h\ge1$, their sum is at most $r\exp(r\gamma^{-r}b_h)$. Thus \eqref{eq:diff} holds with $K=2r+r\gamma^{-r}$, which completes the proof.
\end{proof}

\subsection{Merging parts of the initial set}\label{sec:lower}

We now apply Lemma \ref{lem:closed} to construct a partition of the initially infected set $A$. We shall show that either some part has size at least $n_r=d/t$ or the union of the associated closed sets is closed at threshold $r$.

In each part $W$, we distinguish a vertex $a\in W$, which we call its root. We consider the pair $(W,a)$ and omit $a$ from the notation when the root is clear.
For each nonempty $W\subseteq V_d$ of size less than $n_r$, we define its index to be the unique $j$ such that $n_j\le|W|<n_{j+1}$.
Since we shall count parts up to translation, we need to choose the sets in Lemma \ref{lem:closed} consistently under translations of a part and its root.
We add vertices of $V_d$ coordinatewise modulo two. For $S\subseteq V_d$ and $a\in V_d$, let $S+a=\{x+a:x\in S\}$.
For each $S\subseteq V_d$ with $0\in S$ and $|S|<n_r$, we fix a sequence of sets as in Lemma \ref{lem:closed} for the index of $S$. We make all these choices before sampling $A$.
For $(W,a)$, we take the sequence fixed for $W+a$ and translate each of its sets by $a$. We denote the resulting sets by $H_i(W,a)$, or simply $H_i(W)$, for $0\le i\le j$.
Since translations preserve adjacency, the conclusions of the lemma still hold. Moreover, if we translate both $W$ and $a$ by the same vertex, then $W+a$ remains unchanged. Thus each $H_i(W)$ is translated by that vertex.

We start with the singleton parts $\{a\}$ for $a\in A$, each with root $a$.
For two distinct parts $U,V$ with indices $j,h$, respectively, where $j\ge h$, we allow a merge if
\begin{equation}\label{eq:merge}
 \dist\bigl(H_j(U)\setminus H_{j-h}(U),H_h(V)\bigr)\le 2,
\end{equation}
where $\dist$ denotes the minimum distance between a vertex of the first set and a vertex of the second.
We take this distance to be infinite if either set is empty.
When $j=h$, the condition is symmetric because $H_0(U)=\varnothing$.
We replace $U,V$ by $U\cup V$ and retain the root of $U$. When $j=h$, we may take the parts in either order.
For the probability estimates, we fix in advance a total order on ordered pairs of rooted parts and always merge the first admissible pair. In Lemma \ref{lem:count}, however, we count all rooted parts that can arise from any admissible sequence of merges.
If the new part has size at least $n_r$, we stop immediately. Otherwise, we choose its associated sets as above and continue until no further merge is possible.
Since each merge reduces the number of parts by one, the procedure terminates. The following lemma explains why we use the difference of the two sets in \eqref{eq:merge}.

\begin{lemma}\label{lem:terminal}
If every final part has size less than $n_r$, then the union of the sets $H_j(W)$, where $W$ ranges over the final parts and $j$ is its index, contains $A$ and is closed at threshold $r$.
\end{lemma}

\begin{proof}
Let $H$ denote the union in the statement. Since each part $W$ lies in the corresponding set $H_j(W)$, we have $A\subseteq H$.
We fix $x\notin H$ and consider the parts $W$ for which $H_j(W)$ contains a neighbour of $x$, where $j$ is the index of $W$.
If there is no such part, then $x$ has no neighbour in $H$ and we are done.
We first observe that no two such parts have the same index. Indeed, their associated sets contain neighbours of $x$ at distance at most two from one another, possibly the same neighbour. If the indices were equal, we could still merge the two parts by \eqref{eq:merge}, contrary to the stopping rule.
We may therefore list the parts as $W_1,\ldots,W_s$ with indices $j_1<\cdots<j_s$. Let $j_0=0$.

We claim that for each $i$, every neighbour of $x$ in $H_{j_i}(W_i)$ belongs to $H_{j_i-j_{i-1}}(W_i)$.
This is immediate for $i=1$, since the two sets coincide.
If $i>1$, then any such neighbour outside $H_{j_i-j_{i-1}}(W_i)$ would be at distance at most two from a neighbour of $x$ in $H_{j_{i-1}}(W_{i-1})$. By \eqref{eq:merge}, we could then merge $W_i$ and $W_{i-1}$, again contradicting the stopping rule.
By Lemma \ref{lem:closed}, the set $H_{j_i-j_{i-1}}(W_i)$ is closed at threshold $j_i-j_{i-1}+1$. Since $x\notin H_{j_i-j_{i-1}}(W_i)$, it follows that $H_{j_i}(W_i)$ contains at most $j_i-j_{i-1}$ neighbours of $x$.
Summing these bounds, we may count a neighbour more than once. Thus the number of distinct neighbours of $x$ in $H$ is at most $\sum_{i=1}^s(j_i-j_{i-1})=j_s\le r-1$, as required.
\end{proof}

\subsection{Counting the possible parts}\label{subsec:part-count}

To complete the proof of the lower bound, we need to estimate the number of possible parts. We first count them up to translation, keeping track of their roots.

\begin{lemma}\label{lem:count}
There is a constant $B$ depending only on $r$ such that, for sufficiently large $d$ and each positive integer $k$, the possible rooted parts $(W,a)$ with $|W|=k$ form at most $\exp(Btk)$ translation classes. Here $(W,a)$ and $(W',a')$ belong to the same class if $W+a=W'+a'$. This bound includes pairs formed at the stopping step.
\end{lemma}

\begin{proof}
We translate each part so that its root is $0$ and represent the merges producing a part of size $k$ by an ordered binary tree with $k$ leaves.
Each leaf represents a singleton, and each internal node has two children representing $U,V$ in the order used in \eqref{eq:merge}.
There are at most $4^k$ possible tree shapes. Indeed, we visit each node before its two subtrees, taking the left subtree first. By recording whether each node is a leaf, we can recover the tree from a string of $2k-1$ bits.
For each child, the number of leaves in its subtree determines the size of the corresponding part and hence its index.

We now suppose that the two children $U,V$ of an internal node are known, each translated to have root $0$. Let their indices be $j$ and $h$, respectively, where $j\ge h$. Since we retain the first root, it remains to determine the position of the second child.
By \eqref{eq:merge} and our choice of the associated sets under translation, the vector by which we translate $V$ has the form $u+v+z$, where $u\in H_j(U)\setminus H_{j-h}(U)$, $v\in H_h(V)$ and $z$ has at most two nonzero coordinates.
Indeed, if this vector is $a$, then for some such $u,v$ the vertices $u$ and $v+a$ differ in at most two coordinates. We may therefore take $z=u+v+a$.

Applying \eqref{eq:diff} first with $(j,h)$ and then with $(h,h)$, we see that there are at most $\exp(Kb_h)$ choices for $u$ and at most $\exp(Kb_h)$ choices for $v$.
Taking into account the possible values of $z$, we see that the number of translations is at most
\[
 \left(1+d+\binom d2\right)\exp(2Kb_h)\le\exp(K'b_h)
\]
with $K'=2K+1$ for sufficiently large $d$, since $\ln(1+d+\binom d2)\le t\le b_h$.

To multiply these bounds over the tree, we group the merges according to the smaller of the two child indices. We fix $h\in\{1,\ldots,r-1\}$ and retain the nodes whose subtrees have at least $n_h$ leaves.
If any nodes remain, they form a rooted tree, since every ancestor of a retained node is also retained. Its leaves correspond to pairwise disjoint subtrees of the original tree, each containing at least $n_h$ original leaves. Hence the retained tree has at most $k/n_h$ leaves.
If the retained tree is nonempty, let $a_i$ be the number of nodes with $i$ children for $i=0,1,2$.
Counting the edges in two ways, we obtain $a_1+2a_2=a_0+a_1+a_2-1$, and hence $a_2=a_0-1$.
Whenever the smaller of the two child indices is $h$, both children are retained. It follows that there are at most $k/n_h$ such merges. This bound also holds if the retained tree is empty.
We now count the choices from the leaves to the root. Recalling that $b_h=tn_h$, we see that the logarithm of the number of possible pairs with root $0$ is at most
\[
 k\ln 4+K'\sum_{h=1}^{r-1}\frac{k}{n_h}b_h
 =k\ln 4+K'(r-1)kt.
\]
Since $t\ge1$, we may take $B=\ln4+K'(r-1)$.
\end{proof}

\begin{proof}[Proof of the lower bound in Theorem \ref{thm:cube}]
We choose $C_r=B+K+4>1$ and let $p=e^{-C_rt}$. We first estimate the probability that the merging procedure produces a part of size at least $n_r$.
For a given pair $(W,a)$ with $|W|=k$ to occur, all $k$ vertices of $W$ must be initially infected. Hence the probability that this pair occurs is at most $p^k$.
If a part of size at least $n_r$ occurs, then the first such part has size less than $2n_r$, since both of its children have size less than $n_r$.
For each translation class, we have $2^d$ choices for the root.
Using $e^{Btk}p^k\le e^{-4tk}$ and $tn_r=d$, we deduce from Lemma \ref{lem:count} and the union bound that the probability of producing a part of size at least $n_r$ is at most
\begin{equation}\label{eq:large}
 2^d\sum_{n_r\le k<2n_r} e^{Btk}p^k
 \le \frac{\exp((\ln 2-4)d)}{1-e^{-4t}}.
\end{equation}

We next estimate the probability that $A$ percolates and every final part has size less than $n_r$. By Lemma \ref{lem:terminal}, on this event the union of the associated sets contains $A$ and is closed at threshold $r$. It must therefore contain $[A]_r=V_d$.
Let $\mathcal W$ be the family of all rooted parts $(W,a)$ with $|W|<n_r$ that can arise from any initial set and any admissible sequence of merges, together with all their translates. We count a given set separately for each possible root.
For each $(W,a)\in\mathcal W$ of index $j$, we define $w(W,a)=|H_j(W,a)|$.
Since $b_j=tn_j$ and $n_j\le |W|$, it follows from \eqref{eq:diff} that $w(W,a)\le e^{Kb_j}\le e^{Kt|W|}$.
Grouping the parts according to their sizes and applying Lemma \ref{lem:count}, we obtain
\begin{equation}\label{eq:weight}
 \sum_{(W,a)\in\mathcal W}w(W,a)p^{|W|}
 \le 2^d\sum_{1\le k<n_r}e^{(B+K)tk}p^k
 \le 2^d\frac{e^{-4t}}{1-e^{-4t}}.
\end{equation}

To apply this estimate, we consider ordered lists $((W_1,a_1),\ldots,(W_d,a_d))$ of members of $\mathcal W$ whose underlying sets are pairwise disjoint and contained in $A$.
We denote by $Z_d$ the sum of $\prod_{i=1}^d w(W_i,a_i)$ over all such lists.
Since the sets in a fixed list with specified roots are disjoint, the probability that all their vertices belong to $A$ is $\prod_{i=1}^d p^{|W_i|}$.
Taking expectations and then dropping the disjointness condition from the resulting sum of nonnegative terms, we obtain $\E_p Z_d\le\bigl(\sum_{(W,a)\in\mathcal W}w(W,a)p^{|W|}\bigr)^d$.

We now suppose that $A$ percolates and that every final part has size less than $n_r$. Since the associated closed sets cover $V_d$, the sum of the weights of the final parts is at least $2^d$, even if these sets overlap. On the other hand, each weight is at most $e^{Kb_{r-1}}=e^{K\sqrt d}$.
Thus, after we have chosen fewer than $d$ distinct final parts, the sum of the remaining weights is at least $2^d-de^{K\sqrt d}\ge 2^{d-1}$ for sufficiently large $d$.
It follows that for any ordered list of $i<d$ distinct final parts, the sum of the products of the weights over all extensions by one further part is at least $2^{d-1}$ times the original product. Starting with the empty list and iterating this inequality $d$ times, we obtain $Z_d\ge(2^{d-1})^d$. Indeed, the final parts are pairwise disjoint, so each resulting list occurs in the sum defining $Z_d$.
By Markov's inequality and \eqref{eq:weight}, the probability that percolation occurs and all final parts have size less than $n_r$ is therefore at most
\[
 \frac{\E_p Z_d}{(2^{d-1})^d}
 \le\left(\frac{2e^{-4t}}{1-e^{-4t}}\right)^d.
\]
As $t\to\infty$, both the last bound and the bound in \eqref{eq:large} are at most $e^{-2d}$ for sufficiently large $d$. Adding these bounds, we obtain $\Prob_{e^{-C_rt}}([A]_r=V_d)\le 2e^{-2d}\le e^{-d}$.
Since $e^{-d}<1/2$, it follows by monotonicity that $p_c([2]^d,r)\ge e^{-C_rt}$.
Together with the upper bound proved in Section \ref{sec:upper}, this completes the proof of Theorem \ref{thm:cube}.
\end{proof}

\Needspace{18\baselineskip}

\subsection{Proof of Corollaries \ref{cor:width} and \ref{cor:slow-growth}}\label{subsec:consequences}

We first consider the width of the critical window. Let $\mu_p$ denote the product measure on $\{0,1\}^N$ under which each coordinate equals one with probability $p$.
We say that a family is increasing if changing a zero to a one preserves membership.
We shall use the following form of the sharp threshold theorem of Friedgut and Kalai \cite{FK}.

\begin{theorem}[Friedgut and Kalai {\cite{FK}}]\label{thm:FK}
There is an absolute constant $L>0$ with the following property.
Let $N\ge 2$, and let $\mathcal D$ be a nonempty proper increasing subfamily of $\{0,1\}^N$ invariant under a group of permutations acting transitively on the coordinates.
Suppose that $\mu_{p_0}(\mathcal D)=1/2$ and $0<p_0\le 1/2$.
If $0<\delta<1/4$ and $\xi=L\ln(1/\delta)\ln(1/p_0)/\ln N\le 1/2$, then
\[
 \mu_{(1-\xi)p_0}(\mathcal D)\le\delta
 \quad \text{and} \quad
 \mu_{(1+\xi)p_0}(\mathcal D)\ge 1-\delta.
\]
\end{theorem}

\begin{proof}[Proof of Corollary \ref{cor:width}]
We first verify the hypotheses of Theorem \ref{thm:FK}. We index the $N=2^d$ coordinates by the vertices of $[2]^d$ and let $\mathcal D$ consist of the indicator vectors of percolating sets.
The family $\mathcal D$ is nonempty and proper, since $V_d$ percolates and $\varnothing$ does not.
Moreover, it is increasing and invariant under translations, which act transitively on $V_d$.
Since $\mu_0(\mathcal D)=0$ and $\mu_p(\mathcal D)$ is continuous in $p$, we have $p_0=p_c([2]^d,r)>0$ and $\mu_{p_0}(\mathcal D)=1/2$.
It follows from Theorem \ref{thm:cube} that $p_0\le 1/2$ for sufficiently large $d$ and that
\[
 a=\frac{L\ln(1/p_0)}{\ln N}\le\frac{LC_rt}{d\ln 2}=o(1).
\]
We take $\xi=a\ln(2/\varepsilon)$ and consider two cases according to whether $\xi$ satisfies the upper bound in Theorem \ref{thm:FK}.

\begin{proofcases}
\proofcase{$\xi\le1/2$.} We apply Theorem \ref{thm:FK} with $\delta=\varepsilon/2<1/4$. It follows that the probability of percolation is at most $\varepsilon/2$ at $(1-\xi)p_0$ and at least $1-\varepsilon/2$ at $(1+\xi)p_0$.
By monotonicity, the critical window is contained in $[(1-\xi)p_0,(1+\xi)p_0]$ and hence has width at most $2\xi p_0$.

\proofcase{$\xi>1/2$.} In this case, we first apply Theorem \ref{thm:FK} with a smaller relative change in $p_0$ and then take the union of several independent random sets.
We choose $\delta=\exp(-1/(2a))$, which is less than $1/4$ for sufficiently large $d$, independently of $\varepsilon$.
Since $a\ln(1/\delta)=1/2$, we deduce from Theorem \ref{thm:FK} that $\Prob_{3p_0/2}([A]_r\ne V_d)\le\delta$.
We take $h=\lceil2\xi\rceil$ independent random subsets of $V_d$, each obtained by including vertices independently with probability $3p_0/2$.
In their union, the vertex indicators remain independent and have common inclusion probability $\pi=1-(1-3p_0/2)^h$.
If the union fails to percolate, then all $h$ sets fail to percolate. Hence, by independence, we have $\Prob_{\pi}([A]_r\ne V_d)\le\delta^h\le e^{-\xi/a}=\varepsilon/2$.
Thus the probability of percolation at $p=\pi$ exceeds $1-\varepsilon$, and the critical window is contained in $[0,\pi]$.
As $h\le2\xi+1\le4\xi$, the width of this interval satisfies $\pi\le 3hp_0/2\le6\xi p_0$.
\end{proofcases}

In both cases, the width of the critical window is at most $6\xi p_0$. Substituting the bound on $a$ and recalling that $t=d^{1/2^{r-1}}$, we obtain the desired estimate with $K_r=6LC_r/\ln 2$.
\end{proof}

\begin{proof}[Proof of Corollary \ref{cor:slow-growth}]
Let $T=2^{r-1}$ and $t=d^{1/T}$. As in the proof of Lemma \ref{lem:closed}, we take $D=r2^r$ and let $h=2D$. Since $r=o(\ln\ln d)$, we have $rD=(\ln d)^{o(1)}$ and $\ln t=(\ln d)^{1-o(1)}$. In particular,
\[
 rD+\ln\ln d=o(\ln t).
\]

For the upper bound, we take $p=\exp(-t/256)$. Since $t\to\infty$ and $D_r=128^T/32$, we have $D_r(1+t/256)^T\le d/32$ for sufficiently large $d$. By Lemma \ref{lem:spanning}, the probability of failure is at most $\exp(-4^{-r}d)=o(1)$. Hence $p_c([2]^d,r)\le\exp(-t/256)$.

For the lower bound, we trace the dependence on $r$ in Section \ref{sec:closed}. Whenever we apply Corollary \ref{cor:rank} in the proof of Lemma \ref{lem:closed}, we have $t\le s\le d$. As before, both $d$ and the dimension of the quotient space are at most $d^{2r}=t^D\le s^D$. Moreover, $D\ln s\le D\ln d=o(t)$, and the left hand side of \eqref{eq:rank-range} divided by $s$ is at most
\[
 2^{h+3}(h+1)\ln(2d)\left(\frac1{\sqrt t}+\frac{\ln(2d)}t\right)=o(1),
\]
since $h+\ln\ln d=o(\ln t)$. Thus the conditions in the proof of Corollary \ref{cor:rank} hold uniformly with $a=1/2$. We may therefore use $\gamma=1/(2\cdot4^{h+3})$ throughout. The rest of the proof of Lemma \ref{lem:closed} yields \eqref{eq:diff} with $K=2r+r\gamma^{-r}$.

Since $\ln(1+d+\binom d2)\le t$ for sufficiently large $d$, we may take $B=\ln4+(2K+1)(r-1)$ in the proof of Lemma \ref{lem:count}. We choose $C_r=B+K+4$. Then $\ln C_r=O(rD)=o(\ln t)$, and hence $K\le C_r=t^{o(1)}$ and $d\exp(K\sqrt d)\le2^{d-1}$ for sufficiently large $d$.
It follows that for $p=\exp(-C_rt)$, both \eqref{eq:large} and the estimate for ordered lists following \eqref{eq:weight} hold with these constants. Adding the two bounds as in Subsection \ref{subsec:part-count}, we obtain
\[
 \Prob_p([A]_r=V_d)\le
 \frac{\exp((\ln2-4)d)}{1-e^{-4t}}+
 \left(\frac{2e^{-4t}}{1-e^{-4t}}\right)^d=o(1).
\]
Hence $p_c([2]^d,r)\ge\exp(-C_rt)$. Combining the upper and lower bounds, we obtain
\[
 \ln t-\ln256\le\ln\ln\frac1{p_c([2]^d,r)}
 \le\ln t+\ln C_r.
\]
Since $\ln C_r=o(\ln t)$ and $\ln t=(\ln d)/2^{r-1}$, the desired conclusion follows.
\end{proof}

\section*{Acknowledgements}
This research is supported by the National Key R\&D Program of China under grant number 2024YFA1013900, the NSFC under grant number 12471327, and the China Postdoctoral Science Foundation under grant numbers 2026M793375 and 2026M793413.

\section*{Declarations}
\noindent \textbf{Conflict of interest.} The authors declare that they have no known competing financial interests or personal relationships that could have appeared to influence the work reported in this paper.

\noindent \textbf{Data availability.} No data were used for the research described in this article.

\noindent \textbf{AI~usage.} 
The authors used ChatGPT (GPT-6) to assist in discussing proof strategies, checking proofs, and improving exposition. 
All mathematical arguments and conclusions included in the manuscript were carefully reviewed and independently verified by the authors, who take full responsibility for the content of the work.

\Needspace{8\baselineskip}


\begin{thebibliography}{99}

\addcontentsline{toc}{section}{\refname}
\small\raggedright
\setlength{\itemsep}{.1em}

\bibitem{AL}
M.~Aizenman, J.~L.~Lebowitz,
\newblock Metastability effects in bootstrap percolation,
\newblock J. Phys. A \textbf{21} (1988) 3801--3813.

\bibitem{BB}
J.~Balogh, B.~Bollob\'as,
\newblock Bootstrap percolation on the hypercube,
\newblock Probab. Theory Related Fields \textbf{134} (2006) 624--648.

\bibitem{BBDM}
J.~Balogh, B.~Bollob\'as, H.~Duminil-Copin, R.~Morris,
\newblock The sharp threshold for bootstrap percolation in all dimensions,
\newblock Trans. Amer. Math. Soc. \textbf{364} (2012) 2667--2701.

\bibitem{BBM3}
J.~Balogh, B.~Bollob\'as, R.~Morris,
\newblock Bootstrap percolation in three dimensions,
\newblock Ann. Probab. \textbf{37} (2009) 1329--1380.

\bibitem{BBM}
J.~Balogh, B.~Bollob\'as, R.~Morris,
\newblock Bootstrap percolation in high dimensions,
\newblock Combin. Probab. Comput. \textbf{19} (2010) 643--692.
\arxiv{0907.3097}.

\bibitem{CC}
R.~Cerf, E.~N.~M.~Cirillo,
\newblock Finite size scaling in three-dimensional bootstrap percolation,
\newblock Ann. Probab. \textbf{27} (1999) 1837--1850.

\bibitem{CM}
R.~Cerf, F.~Manzo,
\newblock The threshold regime of finite volume bootstrap percolation,
\newblock Stochastic Process. Appl. \textbf{101} (2002) 69--82.

\bibitem{CLR}
J.~Chalupa, P.~L.~Leath, G.~R.~Reich,
\newblock Bootstrap percolation on a Bethe lattice,
\newblock J. Phys. C Solid State Phys. \textbf{12} (1979) L31--L35.

\bibitem{FK}
E.~Friedgut, G.~Kalai,
\newblock Every monotone graph property has a sharp threshold,
\newblock Proc. Amer. Math. Soc. \textbf{124} (1996) 2993--3002.

\bibitem{GHPS}
J.~Gravner, C.~Hoffman, J.~Pfeiffer, D.~Sivakoff,
\newblock Bootstrap percolation on the Hamming torus,
\newblock Ann. Appl. Probab. \textbf{25} (2015) 287--323.

\bibitem{GH}
J.~Gravner, A.~E.~Holroyd,
\newblock Slow convergence in bootstrap percolation,
\newblock Ann. Appl. Probab. \textbf{18} (2008) 909--928.

\bibitem{GHM}
J.~Gravner, A.~E.~Holroyd, R.~Morris,
\newblock A sharper threshold for bootstrap percolation in two dimensions,
\newblock Probab. Theory Related Fields \textbf{153} (2012) 1--23.

\bibitem{HHQ}
L.~Hambardzumyan, H.~Hatami, Y.~Qian,
\newblock Lower bounds for graph bootstrap percolation via properties of polynomials,
\newblock J. Combin. Theory Ser. A \textbf{174} (2020) 105253.

\bibitem{HM}
I.~Hartarsky, R.~Morris,
\newblock The second term for two-neighbour bootstrap percolation in two dimensions,
\newblock Trans. Amer. Math. Soc. \textbf{372} (2019) 6465--6505.

\bibitem{Holroyd}
A.~E.~Holroyd,
\newblock Sharp metastability threshold for two-dimensional bootstrap percolation,
\newblock Probab. Theory Related Fields \textbf{125} (2003) 195--224.

\bibitem{KMS}
M.~Kang, M.~Missethan, D.~Schmid,
\newblock Bootstrap percolation on the high-dimensional Hamming graph,
\newblock SIAM J. Discrete Math. \textbf{39} (2025) 2142--2188.
\arxiv{2406.13341}.

\bibitem{OD}
R.~O'Donnell,
\newblock Analysis of Boolean Functions,
\newblock Cambridge University Press, Cambridge, 2014, revised version, 2021.

\bibitem{Schonmann}
R.~H.~Schonmann,
\newblock On the behavior of some cellular automata related to bootstrap percolation,
\newblock Ann. Probab. \textbf{20} (1992) 174--193.

\bibitem{Simon}
H.~U.~Simon,
\newblock A tight $\Omega(\log\log n)$-bound on the time for parallel RAM's to compute nondegenerated Boolean functions,
\newblock in Foundations of Computation Theory, Lecture Notes in Comput. Sci. \textbf{158}, Springer, 1983, 439--444.

\bibitem{Slivken}
E.~Slivken,
\newblock Bootstrap percolation on the Hamming torus with threshold 2,
\newblock \arxiv{1407.2317v5} (2017).

\bibitem{Uzzell}
A.~J.~Uzzell,
\newblock An improved upper bound for bootstrap percolation in all dimensions,
\newblock Combin. Probab. Comput. \textbf{28} (2019) 936--960.

\end{thebibliography}
\end{document}